\documentclass[11 pt]{article}

\usepackage{amsmath,amsthm,amsfonts,amssymb,csquotes,epsfig, titlesec, epsfig, float, caption,wrapfig, mathrsfs}
\usepackage[hidelinks]{hyperref}
\usepackage{tikz-cd}
\usepackage{tikz}
\usepackage{tikz-3dplot}
\usepackage{xcolor}
\usepackage{verbatim}
\usepackage{accents}
\usepackage{marvosym}
\usepackage{multirow}
\usepackage{multicol}
\usepackage{listings}
\usepackage[citestyle=alphabetic,bibstyle=alphabetic,backend=bibtex, maxbibnames=10,minbibnames=5,url=false,doi=false,isbn=false]{biblatex}
\usepackage[colorinlistoftodos]{todonotes}
\usepackage[]{enumerate}
\usepackage[american]{babel}

\usetikzlibrary{calc, decorations.pathreplacing,shapes.misc}
\usetikzlibrary{decorations.pathmorphing}
\usepackage[left=1in,top=1in,right=1in]{geometry}
\usepackage{zref-clever}
\zcsetup{cap, abbrev=false}
\usepackage{subcaption}
\usetikzlibrary{shapes.geometric}

\newtheorem{thm}{Theorem}[section]

\newtheorem{lem}[thm]{Lemma}
\newtheorem{lemma}[thm]{Lemma}
\newtheorem{prop}[thm]{Proposition}

\newtheorem{question}[thm]{Question}
\newtheorem{cor}[thm]{Corollary}

\theoremstyle{remark} 
\newtheorem{rem}[thm]{Remark}
\newtheorem{remark}[thm]{Remark}

\theoremstyle{definition} 
 
\newtheorem{definition}[thm]{Definition} 

\titleformat*{\section}{\normalsize \bfseries \filcenter}
\titleformat*{\subsection}{\normalsize \bfseries }
\newtheorem{mainthm}{Theorem}

\makeatletter
\def\namedlabel#1#2{\begingroup
   \def\@currentlabel{#2}
   \label{#1}\endgroup
}
\makeatother

\DeclareFontFamily{U}{mathx}{}
\DeclareFontShape{U}{mathx}{m}{n}{<-> mathx10}{}
\DeclareSymbolFont{mathx}{U}{mathx}{m}{n}
\DeclareMathAccent{\widehat}{0}{mathx}{"70}
\DeclareMathAccent{\widecheck}{0}{mathx}{"71}

\renewbibmacro{in:}{}

\newcommand{\setupzctheorem}[3]{\AddToHook{env/#1/begin}{\zcsetup{countertype={#2=#3}}}}

\setupzctheorem{thm}{thm}{theorem}
\setupzctheorem{lem}{thm}{lemma}
\setupzctheorem{lemma}{thm}{lemma}
\setupzctheorem{prop}{thm}{proposition}
\setupzctheorem{qs}{thm}{question}
\setupzctheorem{question}{thm}{question}
\setupzctheorem{cor}{thm}{corollary}
\setupzctheorem{corollary}{thm}{corollary}
\setupzctheorem{conj}{thm}{conjecture}
\setupzctheorem{conjecture}{thm}{conjecture}
\setupzctheorem{proposal}{thm}{proposal}
\setupzctheorem{obs}{thm}{observation}
\setupzctheorem{rem}{thm}{remark}
\setupzctheorem{remark}{thm}{remark}
\setupzctheorem{ex}{thm}{example}
\setupzctheorem{example}{thm}{example}
\setupzctheorem{notation}{thm}{notation}
\setupzctheorem{df}{thm}{definition}
\setupzctheorem{definition}{thm}{definition}

\setupzctheorem{mainthm}{mainthm}{theorem}
\setupzctheorem{maincor}{mainthm}{corollary}
\setupzctheorem{mainquestion}{mainthm}{question}
\setupzctheorem{mainconj}{mainthm}{conjecture}

\zcRefTypeSetup{question}{
  Name-sg=Question, Name-pl=Questions}
\zcRefTypeSetup{conjecture}{
  Name-sg=Conjecture, Name-pl=Conjectures}
\zcRefTypeSetup{proposal}{
  Name-sg=Proposal, Name-pl=Proposals}
\zcRefTypeSetup{observation}{
  Name-sg=Observation, Name-pl=Observations}
\zcRefTypeSetup{notation}{
  Name-sg=Notation, Name-pl=Notations}
 \newcommand{\eps}{\varepsilon}

\newcommand{\RR}{\mathbb R}
\newcommand{\ZZ}{\mathbb Z}
\newcommand{\CC}{\mathbb C}

\newcommand{\NN}{\mathbb N}
\newcommand{\PP}{\mathbb P}
\newcommand{\LL}{\mathbb L}

\newcommand{\sF}{\mathbf F}
\newcommand{\sG}{\mathbf G}

\newcommand{\stp}{\mathfrak{f}}

\newcommand{\st}{\;:\;}
\newcommand{\sX}{\mathcal X}
\newcommand{\cW}{\mathcal W}
\newcommand{\cO}{\mathcal O}
\newcommand{\tsX}{\widetilde{\sX}}
\newcommand{\thetal}{\tilde{\theta}}

\DeclareMathOperator{\Perf}{Perf}
\DeclareMathOperator{\Tw}{Tw}

\DeclareMathOperator{\dg}{dg}

\DeclareMathOperator{\Exit}{Exit}

\DeclareMathOperator{\conv}{conv}

\DeclareMathOperator{\Cox}{Cox}
 
\usetikzlibrary{decorations.markings}
\usepackage{amsmath}
\usepackage{mathtools}
\usepackage{gensymb}
\usepackage{tikz-3dplot}

\title{\normalsize \textbf{Homological mirror symmetry for the Cox category}}
\author{\normalsize Andrew Hanlon, Jeff Hicks, Jesse Huang}
\date{}

\newcommand{\Addresses}{{\bigskip
  \footnotesize

 \noindent A.~Hanlon, \textsc{Department of Mathematics, University of Oregon}\par\nopagebreak
  \noindent \textit{E-mail address}: \texttt{ahanlon@uoregon.edu}

  \medskip

  \noindent J.~Hicks, \textsc{School of Mathematics and Statistics,  University of St Andrews}\par\nopagebreak
  \noindent \textit{E-mail address}: \texttt{jeff.hicks@st-andrews.ac.uk}

  \medskip

  \noindent J.~Huang, \textsc{Facultad de Matem\'{a}ticas,  Pontificia Universidad Cat\'{o}lica de Chile}\par\nopagebreak
  \noindent \textit{E-mail address}: \texttt{jesse.huang1@uc.cl}

  \medskip

}}

\begin{document}

\maketitle

\begin{abstract}
    The Cox category was recently introduced as a natural home for uniform homological algebra on toric varieties that share the same Cox ring.
    We prove the conjectural homological mirror symmetry equivalence that motivated the definition of the Cox category.
    In fact, we provide three independent proofs of this equivalence that each elucidate different properties of the equivalence and how it interfaces with toric homological mirror symmetry. 
\end{abstract}

\section{Introduction}

The correspondence between the geometry of projective space $\PP^n$ and the algebra of the standard-graded polynomial ring $\Bbbk[x_0, \hdots, x_n]$ is the starting point of algebraic geometry.
An algebraic viewpoint on toric varieties is that they are a natural generalization of projective space where the Cox ring \cite{cox1995homogeneous}, a multi-graded polynomial ring, replaces $\Bbbk[x_0, \hdots, x_n]$. 
However, the correspondence is many-to-one as multiple toric varieties can have the same Cox ring. 
As a result, classical aspects of the algebra-to-geometry dictionary for $\PP^n$ become more subtle when generalized to toric varieties and their multi-graded Cox rings. 

At the level of homological algebra and derived categories, the Cox category introduced in \cite{ballard2025king} provides a uniform invariant for all toric varieties sharing the same Cox ring. 
Moreover, the results of \cite{ballard2025king} show that the Cox category has many properties of $D(\PP^n)$.
In particular, it admits a tilting object built from Bondal-Thomsen line bundles, and the resolution of the diagonal from \cite{hanlon2024resolutions}, which generalizes Beilinson's resolution \cite{beilinson1978coherent}, lifts to the Cox category.

Although \cite{ballard2025king} is entirely algebro-geometric, the construction and some of the proofs were motivated by a conjectural symplectic mirror to the Cox category (see \cite[Section 1.1]{ballard2025king}).
Our main result proves this homological mirror symmetry equivalence.
To that end, we fix a semiprojective toric variety $X$ and let $\sX_1, \hdots, \sX_k$ be the toric Deligne-Mumford stacks corresponding to the chambers of the secondary fan of $X$ (see \zcref{subsec:toricbkg}). If $\stp_1, \hdots, \stp_k$ are the mirror FLTZ stops (see \zcref{subsec:mirrorbkg}), we define
\begin{equation} \label{eq:coxskeldef}
    \stp_{\Cox} \coloneqq \bigcup_{i=1}^k \stp_i .
\end{equation}
Then, the precise version of our main result is as follows:

\begin{mainthm} \label{thm:main}
    There is a pre-triangulated equivalence
    \[ D^{\dg}_{\Cox} (X) \simeq \cW\left(T^* (M_\RR/M), \stp_{\Cox} \right) \]
    where $D^{\dg}_{\Cox} (X)$ is a dg enhancement of the Cox category of $X$, $M$ is the character lattice of $X$, $M_\RR = M \otimes_\ZZ \RR$, and $\cW\left(T^* (M_\RR/M), \stp_{\Cox} \right)$ is the partially wrapped Fukaya category of $T^*(M_\RR/M)$ stopped at $\stp_{\Cox}$.
\end{mainthm}

In fact, we give three proofs of \zcref{thm:main} that illustrate different aspects of the equivalence. 
The first results in several different ways to describe and work with $\stp_{\Cox}$. 
Our second proof produces  $\cW(T^*(M_\RR/M), \stp_{\Cox})$ as a gluing of the $\cW(T^*(M_\RR/M), \stp_i)$, from which HMS for the Cox category follows from its presentation as a gluing and HMS for its ``charts'' by toric stacks. 
As a consequence, this proof presents the pushforward maps from $D^{\dg}_{\Cox}(X)$ to $D(\sX_i)$ as mirrors to stop removal.
Our final proof demonstrates that the tilting bundle on $D^{\dg}_{\Cox}(X)$ can be directly computed by the Floer theory of negative pushoffs of cotangent fibers, giving a proof of Theorem~\ref{thm:main} that is direct and does not rely as extensively on substantial results in the literature.

In addition to providing the anticipated symplectic counterpart to the Cox category, \zcref{thm:main} allows for symplectic tools, such as those developed in \cite{ganatra2020covariantly, ganatra2024sectorial, ganatra2024microlocal}, to be brought directly to bear on problems in the Cox category.
As an illustration, we give a symplectic proof of the $\Theta$-transform lemma, the key technical result underlying the proof of the main theorem in \cite{ballard2025king}, in \zcref{thm:thetatransform}.
The symplectic perspective also makes it apparent why the Cox category does not have a natural monoidal structure and hence is a noncommutative object.
Namely, $\stp_{\Cox}$ is not closed with respect to the fiberwise addition of $T^*(M_\RR/M) \to N_\RR$, which induces the monoidal structure on the mirrors of toric varieties.\footnote{However, the intersection of the $\stp_i$ is closed under fiberwise addition and hence should correspond to a commutative object, a toric stack whose underlying fan is the finest coarsening of all the $\Sigma_i$.}
More philosophically, the introduction of the Cox category is part of a line of work starting in \cite{bai2023rouquier} where structures in partially wrapped Fukaya categories have been applied to problems in algebraic geometry either directly using homological mirror symmetry or using it as inspiration.
This line of research has been particularly fruitful for toric geometry and the corresponding multi-graded commutative algebra \cite{favero2023rouquier,hanlon2024resolutions,favero2024line,ballard2025king}, where simplifying the algebraic proofs \cite{brown2024short,borisov2025hanlon,berkesch2025cellular,han2026minimal} and verifying the symplectic motivation \cite{hanlon2026relating} have been simultaneously productive.
Our paper continues down this path, and we hope the symplectic description of the Cox category will yield further applications and inspire similar constructions in other cases of mirror symmetry.

Our approaches to \zcref{thm:main} draw from the substantial body of work on toric HMS both from the Floer-theoretic \cite{abouzaid2006homogeneous,abouzaid2009morse,hanlon2022aspects} and sheaf-theoretic \cite{bondal2006convex,fang2011categorification,fang2014coherent,zhou2019twisted,kuwagaki2020nonequivariant} perspectives.\footnote{We did not attempt to cite a comprehensive list of the many papers on this subject, and instead focused on those that were particularly influential on the arguments in this paper.} 
We also note that the rather prescient \cite{donovan2021mirror} proves \zcref{thm:main} for two examples, the $A_1$ singularity and the Atiyah flop, before the Cox category was defined in general.

Traditionally, Landau-Ginzburg models have served as mirrors to algebraic varieties that are not Calabi-Yau, such as toric varieties, as opposed to stopped Weinstein manifolds. 
It would be interesting and possibly helpful for generalizing the construction to find a Landau-Ginzburg model mirror to the Cox category.

\begin{question}
    Is there a natural complex-valued (analytic) function on $T^*(M_\RR/M) \simeq (\CC^*)^n$, or some analytic subdomain thereof, whose general fiber has $\stp_{\Cox}$ as a Liouville skeleton?
\end{question}

\subsection{Outline of the proofs}

We now outline in more detail our three proofs of \zcref{thm:main}. First, we note that \zcref{sec:bkg} contains background and conventions on toric geometry (\zcref{subsec:toricbkg}), toric HMS (\zcref{subsec:mirrorbkg}), and the Cox category (\zcref{subsec:coxbkg}), which are relevant to different degrees in the three proofs.

The first proof in \zcref{sec:skeleta} relies largely on \cite{ganatra2024microlocal} and \cite{favero2025homotopy} to reduce the computation of $\cW(T^*(M_\RR/M), \stp_{\Cox})$ to a comparison of $\stp_{\Cox}$ with other stops. 
Namely, \cite{favero2025homotopy} produces a stratification skeleton such that the corresponding microlocal sheaf category has a tilting object with the same endomorphism algebra as the Bondal-Thomsen tilting object. 
Since \cite{ganatra2024microlocal} implies that this microlocal sheaf category is equivalent to a partially wrapped Fukaya category with a stop determined by the stratification, we need to compare this stratification stop to $\stp_{\Cox}$. 
We do so in two steps.
First, we describe the stratification stop in terms of what we call the Bondal stop constructed from the section polytopes of the Bondal-Thomsen line bundles in \zcref{lem:fhskel}.
Then, we show that the Bondal stop coincides with $\stp_{\Cox}$ in \zcref{prop:equalityofskeleta}. 

Our second proof appears in \zcref{sec:pullback} and uses homological mirror symmetry for toric varieties to mirror the construction of $D_{\Cox}^{\dg}(X)$ as glued from the $D^{\dg}(\sX_i)$.
To carry that out, we construct a fully faithful partial adjoint to stop removal in \zcref{app:adjoint} that we then show is mirror to pullback along a birational toric morphism in \zcref{lem:stopremovemirror}.
We then analyze mirror Lagrangians to the BT elements to deduce that inside of the partially wrapped Fukaya category stopped at the FLTZ stop of any toric stack $\tsX$ admitting birational toric morphisms to all $\sX_i$, there is a copy of $\cW(T^*(M_\RR/M), \stp_{\Cox})$ which coincides with the category generated by the images of all the $\cW(T^*(M_\RR/M), \stp_i)$. 
As a result, we obtain a description of $\cW(T^*(M_\RR/M), \stp_{\Cox})$ precisely mirror to the definition of $D^{\dg}_{\Cox}(X)$ as the subcategory of $D^{\dg}(\tsX)$ generated by the $D^{\dg}(\sX_i)$. 

The third proof (\zcref{sec:compute}) proceeds by directly computing the endomorphism algebra of the (pushoffs of) cotangent fibers that are mirror to the Bondal-Thomsen collection in the Cox category.
The endomorphism algebra of the Bondal-Thomsen collection is described in Corollaries 4.26 and 4.28 of \cite{ballard2025king}. 
After giving an explicit cofinal wrapping of the mirror cotangent fibers, we match their endomorphism algebras through a direct computation that was essentially already carried out in \cite{ganatra2024microlocal}.

\subsection{Acknowledgements}

We thank Nick Addington, Matt Ballard, Michael Brown, Christine Berkesch, Lev Borisov, Lauren Cranton Heller, Daniel Erman, David Favero, Ben Gammage, Sheel Ganatra, Zengrui Han, and Peng Zhou for useful discussions.
AH was supported by the National Science Foundation through awards DMS-2549013 and DMS-2549038. 
JH was supported by EPSRC grant EP/Z53528X/1.

\section{Background and notation} \label{sec:bkg}

In this section, we collect background material and set conventions that will be used in later sections. 

\subsection{Toric conventions} \label{subsec:toricbkg}

We fix a lattice $N$ and let $M$ be the dual lattice. 
We write $N_\RR := N \otimes \RR$ and $M_\RR:= M \otimes \RR$. 
Given a fan $\Sigma$ in $N_\RR$, we let $X_\Sigma$ be the corresponding toric variety.
In addition, we denote by $\Sigma(k)$ the set of cones of dimension $k$ in $\Sigma$, and given $\rho \in \Sigma(1)$, we let $u_\rho \in N$ be the primitive generator of $\rho$. 
Following \cite{cox2011toric}, we call $X_\Sigma$ semiprojective if the support $|\Sigma|$ is full-dimensional and convex and there is a strictly convex piecewise-linear function on $\Sigma$.
Equivalently, $\Sigma$ is semiprojective if and only if it is the normal fan of a full-dimensional rational polyhedron. 

We will work with smooth toric Deligne-Mumford stacks in the sense of \cite{borisov2005orbifold}. 
In particular, we define a \emph{stacky fan} to be a pair $(\Sigma, \beta)$ where $\Sigma$ is a fan on $N_\RR$ and $\beta \colon \ZZ^{\Sigma(1)} \to N$ is a homomorphism such that $\beta(e_\rho) = b_\rho u_\rho$ for all $\rho \in \Sigma(1)$ where $e_\rho \in \ZZ^{\Sigma(1)}$ are the standard basis vectors and $b_\rho \in \ZZ_{>0}$. 
Given a stacky fan, we let $\sX_{\Sigma, \beta}$ be the corresponding toric stack defined in \cite[Section 2]{borisov2005orbifold}, which is a smooth Deligne-Mumford stack when $\Sigma$ is simplicial by \cite[Proposition 3.2]{borisov2005orbifold}. 
We will call $\sX_{\Sigma, \beta}$ semiprojective when the coarse moduli variety $X_\Sigma$ is semiprojective. 
We will write $D(\sX_{\Sigma, \beta})$ for the bounded derived category of coherent sheaves on $\sX_{\Sigma, \beta}$. 

Suppose that $(\Sigma, \beta)$ is a stacky fan and $\Sigma$ is simplicial, we call $\sF \colon |\Sigma| \to \RR$ a \emph{support function} on $(\Sigma, \beta)$ if $\sF$ is piecewise linear on $\Sigma$ and $b_\rho \sF(u_\rho) \in \ZZ$ for all $\rho \in \Sigma(1)$. 
Following \cite[Section A.1]{barbieri2026monodromy}, we note that $\sF$ determines a (equivariant) line bundle $\cO_{\sX_{\Sigma,\beta}} (\sF)$ on $\sX_{\Sigma, \beta}$ that is unique up to a natural action of $M$ on the space of support functions.

As described in \cite[Section A.1]{barbieri2026monodromy},there is a dg category $\check{C}(\sX_{\Sigma,\beta})$ whose objects are the $\cO_{\sX_{\Sigma,\beta}}(\sF)$ for $\sF$ a support function on $(\Sigma, \beta)$ and morphisms are given by \v{C}ech complexes with respect to the canonical toric \v{C}ech cover.
By \cite[Proposition A.5]{barbieri2026monodromy}, the pre-triangulated closure of $\check{C}(\sX_{\Sigma,\beta})$ is a dg-enhancement of $D(\sX_{\Sigma,\beta})$, and we denote the pre-triangulated closure by $D^{\dg}(\sX_{\Sigma,\beta})$. 

Going forward, assume $\sX_{\Sigma, \beta}$ is smooth and semiprojective. 
There is a distinguished set of line bundles on $\sX_{\Sigma,\beta}$ corresponding to points of $M_\RR/M$. 
\begin{definition} \label{def:BT}
    Let $\theta \in M_\RR/M$, the Bondal-Thomsen line bundle associated to $\theta$ is 
    \[ \cO_{\sX_{\Sigma,\beta}} (D_\theta) \coloneq \cO_{\sX_{\Sigma,\beta}}(\sF_{\thetal}) \] 
    where $\thetal \in M_\RR$ is any lift of $\theta$ and $b_\rho \sF_{\thetal}(u_\rho) = \lceil b_\rho \langle \thetal, u_\rho \rangle \rceil$ for all $\rho \in \Sigma(1)$.
    We call the set 
    \[ \Theta_{\sX_{\Sigma, \beta}} = \{ \cO_{\sX_{\Sigma,\beta}}(D_\theta) \st \theta \in M_\RR/M\} \subseteq \mathrm{Pic}(\sX_{\Sigma, \beta})  \] 
    the Bondal-Thomsen collection of $\sX_{\Sigma, \beta}$ and write simply $\Theta$ when the ambient toric stack is understood.
\end{definition}

To the best of our knowledge, the set $\Theta_{\sX_{\Sigma, \beta}}$ of line bundles first appears in \cite{thomsen2000frobenius} as the summands of the pushforward of the structure sheaf under toric Frobenius and was suggested to generate the derived category in \cite{bondal2006convex}. 
See also \cite[Section 2.3]{hanlon2024resolutions} and \cite[Definition 2.12]{ballard2025king}. 
The notation in \zcref{def:BT} is justified by the fact that the line bundle $\cO_{\sX_{\Sigma,\beta}}(D_\theta)$ is independent of the choice of lift $\thetal$ as two different choices give rise to linearly equivalent support functions.

As in \cite[Definition 2.27]{ballard2025king}, we call $(\Sigma', \beta')$ a stacky refinement of $(\Sigma,\beta)$ if $\Sigma'$ refines $\Sigma$ and there is a homomorphism $\Phi \colon \ZZ^{\Sigma'(1)} \to \ZZ^{\Sigma(1)}$ such that $\Phi \circ \beta = \beta'$. 
If $(\Sigma',\beta')$ is a stacky refinement of $(\Sigma, \beta)$, \cite[Remark 4.5]{borisov2005orbifold} implies that there is an induced toric morphism $\sX_{\Sigma',\beta'} \to \sX_{\Sigma,\beta}$.

\subsection{Toric homological mirror symmetry} \label{subsec:mirrorbkg}

Toric homological mirror symmetry can be understood either directly via Floer theory \cite{abouzaid2009morse,hanlon2022aspects} or by passing through a microlocal sheaf category using \cite{ganatra2024microlocal} and comparing the microlocal sheaf category to the derived category of the toric variety \cite{fang2011categorification,kuwagaki2020nonequivariant}. 
In \zcref{sec:skeleta}, we will rely on some microlocal calculations largely as a black box.
However, we will use the Floer-theoretic HMS functor and its properties directly in \zcref{sec:pullback}, and \zcref{sec:compute} involves Floer-theoretic calculations similar to those in \cite{abouzaid2006homogeneous}.
Therefore, in this section, we set notation for the Floer-theoretic toric HMS correspondence. 
For those who prefer the microlocal approach to toric HMS, we make a few remarks on how to translate our arguments to that framework in \zcref{rem:micropullback} and \zcref{rem:microlocalcompute}.
 
Turning to the task at hand, if $\sX_{\Sigma, \beta}$ is a smooth semiprojective toric Deligne-Mumford stack associated to a stacky fan $(\Sigma, \beta)$, we let 
\begin{equation} \label{eq:fltzdef} 
\LL_{\Sigma, \beta} = \bigcup_{\sigma \in \Sigma} \{ (m,u) \st u \in \sigma \text{ and } b_\rho \langle m, u_\rho \rangle \in \ZZ \text{ for all } \rho \in \sigma(1) \} \subset M_\RR/ M \times N_\RR = T^*(M_\RR/M) 
\end{equation}
be the FLTZ skeleton associated to the stacky fan $(\Sigma, \beta)$ after \cite{fang2011categorification,fang2014coherent}.
We call the underlying stratification of $M_\RR/M$ given by the oriented hyperplanes $b_\rho \langle m , u_\rho \rangle \in \ZZ$, the Bondal stratification \cite{bondal2006convex}. 
We further set $\stp_{\Sigma, \beta} = \partial_\infty \LL_{\Sigma,\beta}$ and let
\begin{equation} \label{eq:torichms} 
    \Psi_{\Sigma, \beta} \colon \cW(T^*(M_\RR/M), \stp_{\Sigma, \beta}) \xrightarrow{\sim} D^{\dg}(\sX_{\Sigma, \beta})
\end{equation}
be the pre-triangulated toric HMS equivalence from \cite[Theorem A.3]{barbieri2026monodromy}, which is the stacky version of the Floer-theoretic toric HMS functor of \cite{abouzaid2009morse} that was adapted to the modern implementation of partially wrapped Fukaya categories in \cite{hanlon2022aspects}.
Here, we use the definition of $\cW(T^*(M_\RR/M), \stp_{\Sigma, \beta})$ in \cite{ganatra2024sectorial}.
In particular, an object of $\cW(T^*(M_\RR/M), \stp_{\Sigma, \beta})$ is an exact Lagrangian $L$ that is cylindrical at infinity and satisfies $\partial_\infty L \cap \stp_{\Sigma, \beta} = \emptyset$ and is equipped with grading/orientation data.
We note that $T^*(M_\RR/M)$ has canonical grading/orientation data as do the zero section, cotangent fibers, and any Lagrangian Hamiltonian isotopic to those, see \cite[Section 5.3]{ganatra2024microlocal}.
Associated to each cylindrical exact Lagrangian $L$ is a wrapping category \cite[Section 2.1]{ganatra2024sectorial} which roughly consists of cylindrical at infinity exact Lagrangians isotopic to $L$ with morphisms given by positive isotopies in the sense of \cite[Definition 3.22]{ganatra2020covariantly}. 
The wrapping category of each $L$ is filtered and given a cofinal wrapping sequence $L^i$ of $L$, the cohomology of morphism spaces in $\cW(T^*(M_\RR/M), \stp_{\Sigma, \beta})$ are given by
\[ H^\bullet\hom(L,K) \simeq \varinjlim_i HF^\bullet (L^i, K) \]
as described in detail in \cite[Section 2.3]{ganatra2024sectorial}. 

\begin{remark} \label{rem:categorynotation}
We also use some categorical terminology from \cite{ganatra2024sectorial}. 
In particular, a pre-triangulated equivalence between $A_\infty$ categories is a functor that is fully faithful and whose image generates. 
Also, given an $A_\infty$ category $\mathcal{C}$, we write $\Tw \mathcal C$ for its pre-triangulated closure and $\Perf \mathcal C$ for its idempotent completed pre-triangulated closure. 
\end{remark}

In this paper, we will need to understand objects of $\cW(T^*(M_\RR/M), \stp_{\Sigma, \beta})$ that map to line bundles in $D^{\dg}(\sX_{\Sigma, \beta})$ under $\Psi_{\Sigma, \beta}$ following \cite{abouzaid2009morse,hanlon2019monodromy,hanlon2022aspects,barbieri2026monodromy}.
Given a piecewise linear function $\sF$ on $N_\RR$, we consider smoothings of the form 
\[ H^{\sF, g}(u) = \int_{N_\RR} \sF(u - x) \eta_{g(r)}(x) \, dx = \int_{N_\RR} \sF(u - g(r) x) \eta(x) \, dx \]
where $g\colon \RR_{\geq 0} \to \RR_{\geq 0}$ is a smooth function that is constant near $0$, $\eta \colon N_\RR \to \RR$ is a smooth symmetric mollifier supported on the ball of radius $1$, we set $\eta_t(u) = t^{-n} \eta(u/t)$, and $r = | u |$ is the length of $u$ with respect to a Euclidean metric on $N_\RR$. 
To estimate the derivative and understand the resulting Lagrangian section of $T^*(M_\RR/M) \to N_\RR$, we note that
\begin{equation} \label{eq:convolvederivative}
    dH^{\sF,g}_u (v) = \int_{N_\RR} \left[ d\sF_{u - g(r)x} (v) - \frac{g'(r)}{r} d\sF_{u-g(r)x}(x) u \cdot v \right] \eta(x) \, dx 
\end{equation}
by the calculation in \cite[Lemma 3.1]{hanlon2022aspects} using $\cdot$ to denote the Euclidean inner product and identifying $N_\RR$ with its tangent space.
It follows that if we choose $g$ so that $g(r) = \eps r$ in the complement of a compact set, then $H^{\sF, g}$ is cylindrical at infinity in the sense that it is homogeneous of degree one in the complement of a compact set.

We will soon take $\sF$ to be a perturbation of a support function on $(\Sigma, \beta)$, but first, we define the class of perturbations we allow.
\begin{definition}\label{def:plpush}
    If $\Sigma$ is a fan on $N_\RR$, a function $\sG \colon |\Sigma| \to \RR$ is a \emph{pushoff function} for $\Sigma$ if $\sG$ is piecewise linear on $\Sigma$ and $\sG(u_\rho) > 0$ for all $\rho$ in $\Sigma(1)$. 
\end{definition}

If $|\Sigma| \neq N_\RR$ and we are given $\sF \in \mathrm{SF}(\Sigma,\beta)$, a pushoff function $\sG$ for $\Sigma$, and $a \geq 0$, we will always implicitly extend $\sF - a \sG$ to $N_\RR$ to a continuous family of piecewise linear functions that monotonically approach $+\infty$ pointwise in the complement of $|\Sigma|$ as $a$ approaches $0$. 
For example, we can extend $\Sigma$ to a complete fan $\hat{\Sigma}$ and extend $\sF - a \sG$ to take value $1/a$ on the generators of rays in $\hat{\Sigma}(1) \setminus \Sigma(1)$. 
We can now define the Lagrangians of interest.

\begin{definition} \label{def:troplagsection}
    For $\sF \in \mathrm{SF}(\Sigma, \beta)$, the cylindrical at infinity tropical Lagrangian section $L^a_\eps(\sF) \in \mathrm{Ob}\left(\cW(T^*(M_\RR/M), \stp_{\Sigma, \beta}) \right)$ associated to $\sF$ for sufficiently small $a, \eps >0$ is the graph of $dH^{\sF -a \sG, g}$ where $\sG$ is any pushoff function for $\Sigma$, $g(r) = \eps r$ in the complement of a compact set, and the grading/orientation data on $L^a_\eps(\sF)$ is induced from that of a cotangent fiber via the flow of $H^{\sF -a \sG, g}$.
\end{definition}

Let us now justify \zcref{def:troplagsection} by demonstrating that $L^a_\eps(\sF)$ avoids $\stp_{\Sigma, \beta}$ at infinity. 
Suppose all conditions in \zcref{def:troplagsection} are satisfied. 
Continuing from \eqref{eq:convolvederivative} and following \cite[Lemma 3.1]{hanlon2022aspects}, we obtain that there is a constant $C_{\sF, \sG}$ such that
\begin{equation} \label{eq:closetostop} 
\left| dH^{\sF-a\sG, g}(u_\rho) - \sF(u_\rho) + a\sG(u_\rho) \right| \leq \eps C_{\sF,\sG} 
\end{equation}
in the complement of a compact subset of the cone 
\begin{equation} \label{eq:openstarcone}
    U^\eps_\rho = \mathrm{cone} \{ u \in N_\RR \st |u| = 1, u \in \mathrm{star}(\rho), \text{ and } d(u, \sigma) > \eps \text{ for all } \sigma \in \hat{\Sigma} \text{ such that } \rho \not\in \sigma \}
\end{equation}
for all $\rho \in \Sigma(1)$ and where $\hat{\Sigma}$ is a complete fan on which we have extended $\sF - a\sG$ as above.\footnote{In the main body of the text, we will write simply $\Sigma$ rather than $\hat{\Sigma}$ when we've implicitly extended as the choice of extension will not be relevant to our arguments.} 
Since $b_\rho \sF(u_\rho) \in \ZZ$, it follows from \eqref{eq:closetostop} that $L^a_\eps(\sF) \cap \partial_\infty \stp_{\Sigma, \beta} = \emptyset$ for sufficiently small $\eps$ and $0 < a < \min_{\rho \in \Sigma(1)} \frac{1}{b_\rho \sG(u_\rho)}$.
Moreover, we also see that $L^a_\eps(\sF)$ is independent of $a$, $\sG$, $g$, $\eps$, and the choice of extension of $\sF-a\sG$ by taking the Hamiltonian isotopy given by the convex combination of the underlying Hamiltonians after first shrinking $a, \eps$ if necessary. 
As such, we will also drop $a,\eps$ and write $L(\sF) = L^a_{\eps}(\sF)$ when only the underlying object of $\cW(T^*(M_\RR/M), \stp_{\Sigma, \beta})$ is relevant. 
The calculations that we have just presented closely follow \cite[Section A.2]{barbieri2026monodromy} where the only difference is that a specific choice of $\sG$ is made in \emph{loc. cit.}
In particular, \cite[Theorem A.1]{barbieri2026monodromy} implies that
\begin{equation} \label{eq:mirrorlinebundles}
    \Psi_{\Sigma, \beta}(L(\sF)) = \cO_{\sX_{\Sigma, \beta}}(\sF)
\end{equation}
for all $\sF \in \mathrm{SF}(\Sigma,\beta)$. 

We will also need to consider one other class of objects of $\cW(T^*(M_\RR/M), \stp_{\Sigma,\beta})$ that turn out to be isomorphic to tropical Lagrangian sections. 

\begin{definition} \label{def:btlagrangian}
Given $\theta \in M_\RR/M$, we let the Bondal-Thomsen Lagrangian $L_\theta$ be (a smoothing of) the inward conormal to a small ball around $\theta$ so that $L_\theta \cap \stp_{\Sigma, \beta} = \emptyset$. 
\end{definition}

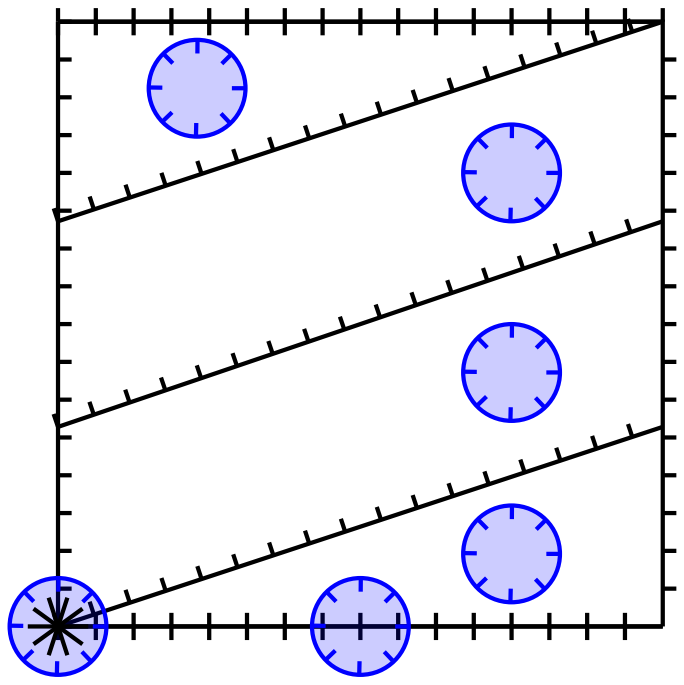
\begin{figure}
    \begin{center}
    \begin{tikzpicture}[decoration=border]
    \begin{scope}[scale=4]

    \draw [thick, postaction={draw,decorate, black, decoration={border, amplitude=0.09cm, angle=90, segment length = .25cm}}]
         (0,1) -- (0,0) -- (1,0);
    \draw [thick, postaction={draw,decorate, black, decoration={border, amplitude=0.09cm, angle=90, segment length = .25cm}}]
         (0,1) -- (1,1) -- (1,0);
    \draw [thick, postaction={draw,decorate, black, decoration={border, amplitude=0.09cm, angle=270, segment length = .25cm}}]
         (0,0) -- (1,0);
    \draw [thick, postaction={draw,decorate, black, decoration={border, amplitude=0.09cm, angle=270, segment length = .25cm}}]
         (0,1) -- (1,1);
    \draw [thick, postaction={draw,decorate, black, decoration={border, amplitude=0.09cm, angle=90, segment length = .25cm}}]
        (0,0) -- (1,0.33);
    \draw [thick, postaction={draw,decorate, black, decoration={border, amplitude=0.09cm, angle=90, segment length = .25cm}}]
        (0,0.33) -- (1,0.67);
    \draw [thick, postaction={draw,decorate, black, decoration={border, amplitude=0.09cm, angle=90, segment length = .25cm}}]
        (0,0.67) -- (1,1);
        
     \draw[thick, blue, fill, fill opacity = 0.2, postaction={draw,decorate, blue, decoration={border, amplitude=0.09cm, angle=90, segment length = .25cm}}] (0, 0) circle (0.08); 
     \draw[thick, blue, fill, fill opacity = 0.2, postaction={draw,decorate, blue, decoration={border, amplitude=0.09cm, angle=90, segment length = .25cm}}] (0.5, 0) circle (0.08); 
     \draw[thick, blue, fill, fill opacity = 0.2, postaction={draw,decorate, blue, decoration={border, amplitude=0.09cm, angle=90, segment length = .25cm}}] (0.75, 0.12) circle (0.08); 
     \draw[thick, blue, fill, fill opacity = 0.2, postaction={draw,decorate, blue, decoration={border, amplitude=0.09cm, angle=90, segment length = .25cm}}] (0.75, 0.42) circle (0.08); 
    \draw[thick, blue, fill, fill opacity = 0.2, postaction={draw,decorate, blue, decoration={border, amplitude=0.09cm, angle=90, segment length = .25cm}}] (0.75, 0.75) circle (0.08); 
    \draw[thick, blue, fill, fill opacity = 0.2, postaction={draw,decorate, blue, decoration={border, amplitude=0.09cm, angle=90, segment length = .25cm}}] (0.23, 0.89) circle (0.08); 
    
    \foreach \i in {0,...,9}
    {
        \pgfmathtruncatemacro{\y}{36*\i}
        \draw[thick] (0,0)-- (\y:.05) ;
    }

    \end{scope}
    \end{tikzpicture}
    \end{center}
    \caption{The six Hamiltonian isotopy classes of Bondal-Thomsen Lagrangians on the mirror to a Hirzebruch surface of type three.}
    \label{fig:h3btlagrangians}
\end{figure}

See \zcref{fig:h3btlagrangians} for an example of the Bondal-Thomsen Lagrangians.
Note that if $\theta \not\in (b_\rho u_\rho)^\perp$ for all $\rho \in \Sigma(1)$, then $L_\theta$ is Hamiltonian isotopic to the cotangent fiber over $\theta$ in the complement of $\stp_{\Sigma, \beta}$.
In that case and without stacky fans, \cite[Lemma 3.14]{hanlon2022aspects} shows that $L_\theta$ is Hamiltonian isotopic to a tropical Lagrangian section in the complement of $\stp_{\Sigma, \beta}$. 
That argument was generalized to positive pushoffs of cotangent fibers in \cite[Proposition A.8]{barbieri2026monodromy} and applies equally well to $L_\theta$ as we now demonstrate.

\begin{prop} \label{prop:BTlagrangianisotopy}
For every $\theta \in M_\RR/M$, we have that $L_\theta$ is Hamiltonian isotopic to $L(\sF_{\thetal})$ among cylindrical at infinity Lagrangians avoiding $\stp_{\Sigma, \beta}$ where $\thetal \in M_\RR$ is any lift of $\theta$ and $\sF_{\thetal}(u_\rho) = \lceil \langle \thetal, u_\rho \rangle \rceil$ for all $\rho \in \Sigma(1)$.
\end{prop}
\begin{proof}
    After perturbing $L_\theta$ by a concave function on the disk around $\theta$ and lifting to $T^*M_\RR$ near our chosen representative $\thetal \in M_\RR$, we obtain a Lagrangian section $\tilde{L}_\theta = \text{graph}(df)$ where $f \colon N_\RR \to \RR$ is smooth and satisfies that for all $\rho \in \Sigma(1)$, $\langle \thetal, u_\rho \rangle - df(u_\rho)$ is small and positive in the intersection of the small ball around $\thetal$ supporting $\tilde{L}_\theta$ and the half-space $\{ m \in M_\RR \st \langle m - \thetal, u_\rho \rangle < 0 \}$.
    In particular, 
    \begin{equation} \label{eq:lthetaestimate} \lceil b_\rho \langle \thetal, u_\rho \rangle \rceil - 1 < b_\rho df(u_\rho) < \lceil b_\rho \langle \thetal, u_\rho \rangle \rceil 
    \end{equation} 
    on $U^\eps_\rho$ for all $\rho \in \Sigma(1)$ and small $\eps > 0$. 
    Similarly, \eqref{eq:closetostop} implies that 
    \[  \lceil b_\rho \langle \thetal, u_\rho \rangle \rceil - 1 = b_\rho \sF_{\thetal}(u_\rho) -1 < b_\rho dH(u_\rho) < b_\rho \sF_{\thetal}(u_\rho) = \lceil b_\rho \langle \thetal, u_\rho \rangle \rceil \]
     on $U^\eps_\rho$ for all $\rho \in \Sigma(1)$ and small $\eps > 0$ where $H$ is the Hamiltonian used to define $L(\sF_{\thetal} )$.
    It follows that $b_\rho (tdf(u_\rho) + (1-t)dH(u_\rho)) \not\in \ZZ$ for all $t \in [0,1]$ on $U^\eps_\rho$ for all $\rho \in \Sigma(1)$ and small $\eps > 0$.
    In particular, we have a cylindrical Hamiltonian isotopy between $\tilde{L}_\theta$ and the graph of $dH$ that avoids the preimage of $\stp_{\Sigma, \beta}$ in $T^*M_\RR$ inducing a quasi-isomorphism $L_\theta \simeq L(\sF_{\thetal})$ in $(T^*(M_\RR/M), \stp_{\Sigma, \beta})$.
\end{proof}

\begin{figure}
    \begin{center}
    \begin{tikzpicture}[decoration=border]
    \begin{scope}[scale=3]

    \draw [thick, postaction={draw,decorate, black, decoration={border, amplitude=0.09cm, angle=90, segment length = .25cm}}]
         (0,1) -- (0,0) -- (1,0);
    \draw [thick, postaction={draw,decorate, black, decoration={border, amplitude=0.09cm, angle=90, segment length = .25cm}}]
         (0,1) -- (1,1) -- (1,0);
    \draw [thick, postaction={draw,decorate, black, decoration={border, amplitude=0.09cm, angle=270, segment length = .25cm}}]
        (0,1) -- (1,0);
    \draw[thick, blue, fill, fill opacity = 0.2, postaction={draw,decorate, blue, decoration={border, amplitude=0.09cm, angle=90, segment length = .25cm}}] (0.75, 0.75) circle (0.1); 
    \node[label=left:{$\theta$}] at (0.75,0.75) {$\bullet$};
    \foreach \i in {0,...,9}
    {
        \pgfmathtruncatemacro{\y}{36*\i}
        \draw[thick] (0,0)-- (\y:.05) ;
    }

    \draw[ultra thick, ->] (1.15, 0.5) -- (1.35, 0.5);
    \draw[ultra thick, ->] (2.65, 0.5) -- (2.85, 0.5);

    \begin{scope}[shift = {(1.5, 0)}]
    \draw [thick, postaction={draw,decorate, black, decoration={border, amplitude=0.09cm, angle=90, segment length = .25cm}}]
         (0,1) -- (0,0) -- (1,0);
    \draw [thick, postaction={draw,decorate, black, decoration={border, amplitude=0.09cm, angle=90, segment length = .25cm}}]
         (0,1) -- (1,1) -- (1,0);
    \draw [thick, postaction={draw,decorate, black, decoration={border, amplitude=0.09cm, angle=270, segment length = .25cm}}]
        (0,1) -- (1,0);
    \draw[thick, blue, fill, fill opacity = 0.2, postaction={draw,decorate, blue, decoration={border, amplitude=0.09cm, angle=270, segment length = .25cm}}] (0.75, 0.75) circle (0.2); 
    \node[label=left:{$\theta$}] at (0.75,0.75) {$\bullet$};
    \foreach \i in {0,...,9}
    {
        \pgfmathtruncatemacro{\y}{36*\i}
        \draw[thick] (0,0)-- (\y:.05) ;
    }
    \end{scope}

    \begin{scope}[shift = {(3, 0)}]
    \draw [thick, postaction={draw,decorate, black, decoration={border, amplitude=0.09cm, angle=90, segment length = .25cm}}]
         (0,1) -- (0,0) -- (1,0);
    \draw [thick, postaction={draw,decorate, black, decoration={border, amplitude=0.09cm, angle=90, segment length = .25cm}}]
         (0,1) -- (1,1) -- (1,0);
    \draw [thick, postaction={draw,decorate, black, decoration={border, amplitude=0.09cm, angle=270, segment length = .25cm}}]
        (0,1) -- (1,0);
    \draw[thick, blue, fill, fill opacity = 0.2, postaction={draw,decorate, blue, decoration={border, amplitude=0.09cm, angle=90, segment length = .25cm}}] plot [smooth cycle, tension=0.5] coordinates { (0.8,0.95) (0.95,0.8) (0.95,0.28) (0.85,0.2) (0.2,0.85) (0.28,0.95) };
    \node[label=left:{$\theta$}] at (0.75,0.75) {$\bullet$};
    \foreach \i in {0,...,9}
    {
        \pgfmathtruncatemacro{\y}{36*\i}
        \draw[thick] (0,0)-- (\y:.05) ;
    }
    \end{scope}
    
    \end{scope}
    \end{tikzpicture}
    \end{center}
    \caption{For $\thetal = (3/4, 3/4)$ in the mirror to $\PP^2$, there is an isotopy from $L_\theta$ on the left to $L(\sF_{\thetal})$ on the right as guaranteed in the proof of \zcref{prop:BTlagrangianisotopy}.}
    \label{fig:p2BTwrapping}
\end{figure}
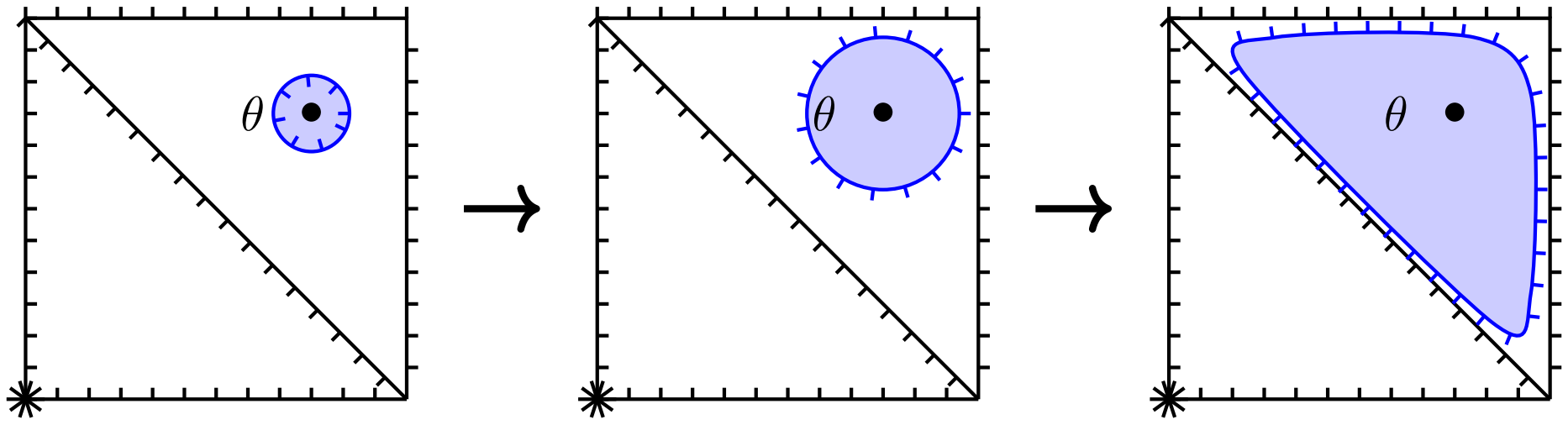

Figure~\ref{fig:p2BTwrapping} demonstrates an isotopy from $L_\theta$ to $L(\sF_{\thetal})$ for $\sX_{\Sigma, \beta} = \PP^2$ and a value of $\theta$ so that the mirror Lagrangian to $L_\theta$ is $\cO(-1)$.
Note that in this example, there are three distinct Bondal-Thomsen Lagrangians that correspond to the Beilinson line bundles $\cO, \cO(-1), \cO(-2)$, which is also the Bondal-Thomsen collection on $\PP^2$.
More generally, from \eqref{eq:mirrorlinebundles} and \zcref{prop:BTlagrangianisotopy}, we immediately obtain an identification between Bondal-Thomsen line bundles and Lagrangians.

\begin{cor} \label{cor:BTmatching}
    For any smooth semiprojective toric Deligne-Mumford stack $\sX_{\Sigma, \beta}$, we have
    \[ \Psi_{\Sigma, \beta} (L_\theta) = \cO_{\sX_{\Sigma, \beta}}(D_\theta) \]
    for all $\theta \in M_\RR/M$. 
\end{cor}

Although \cite{hanlon2024resolutions} gives an algebro-geometric proof that $\Theta_{\sX_{\Sigma, \beta}}$ generates $D(\sX_{\Sigma, \beta})$, the same conclusion follows from \zcref{cor:BTmatching} and \cite[Proposition 5.22]{ganatra2024microlocal}. 
In fact, a similar calculation, carried out in the realm of microlocal sheaves rather than cylindrical exact Lagrangians, underlies the proof of generation by Bondal-Thomsen line bundles in \cite{favero2023rouquier}. 

\subsection{The Cox category and its mirror stop} \label{subsec:coxbkg}

We will now define the Cox category following \cite{ballard2025king}.
We fix a set $\Sigma(1)$ of primitive lattice vectors in $N$. 
As in \cite{ballard2025king}, we can assume that $\Sigma(1)$ is the set of rays of a fan $\Sigma$ for a background semiprojective toric variety $X$, but $\Sigma(1)$ is the only input required to define the Cox category.

From $\Sigma(1)$, we obtain a secondary fan $\Sigma_{GKZ}$ whose top-dimensional cones $\Gamma_1, \hdots, \Gamma_k$ are referred to as chambers and correspond to a finite set of simplicial semiprojective fans $\Sigma_1, \hdots, \Sigma_k$ whose rays are subsets of $\Sigma(1)$.
For each $i = 1, \hdots, k$, we let $\sX_i$ be the smooth toric Deligne-Mumford stack associated to $\Sigma_i$.
That is, the stacky fan associated for $\sX_i$ is $(\Sigma_i, \beta_i)$ where $\beta_i(e_\rho) = u_\rho$ for all $\rho \in \Sigma_i(1)$. 
See \cite[Chapters 14 and 15]{cox2011toric} and \cite[Section 2.1]{ballard2025king} for more details on the construction of the secondary fan and associated toric stacks.

By \cite[Section 3.1]{ballard2025king}, there exists a simplicial stacky fan $(\widetilde{\Sigma}, \tilde{\beta})$ that is a stacky refinement of $(\Sigma_i, \beta_i)$ for all $i =1, \hdots, k$. 
We denote the associated toric stack by $\tsX \coloneq \sX_{\widetilde{\Sigma}, \tilde{\beta}}$ and write the toric morphisms induced by the stacky refinements as $\pi_i \colon \tsX \to \sX_i$. 
We can then define the Cox category following \cite[Definition 1.1]{ballard2025king}. 

\begin{definition} \label{def:coxcategory} The Cox category of $\Sigma(1)$, or equivalently $X$, is denoted $D_{\Cox}(\Sigma(1)) = D_{\Cox}(X) = D_{\Cox}$ and defined to be the full triangulated subcategory of $D(\tsX)$ generated by all $\pi_i^*D(\sX_i)$ for $i = 1, \hdots, k$. 
\end{definition}

The Cox category is independent of the choice of $\tsX$ by \cite[Corollary 3.9]{ballard2025king}. 
Note that there are several ways to enhance $D_{\Cox} (X)$ to a dg category $D^{\dg}_{\Cox}(X)$. 
For example, we can define $ D^{\dg}_{\Cox} (X)$ as the subcategory of a dg enhancement of $D(\tsX)$ generated by all of the $\pi_i^*D^{\dg}(\sX_i)$. 
Alternatively, we can use a dg version of the Grothendieck construction in the appendix of \cite{ballard2025king}. 
In the end, the exact dg model is irrelevant to the main theorem as $D^{\dg}_{\Cox} (X)$ admits a tilting bundle; see, for example, \cite[Remark 2.1]{bodzenta2015dg}.

There are natural Bondal-Thomsen line bundles in $D_{\Cox}(X)$ as defined in \cite[Definition 4.1]{ballard2025king}.
 Namely, given $\theta \in M_\RR/M$ , we let $\cO_{\Cox}(D_\theta) \coloneq \pi_i^* \cO_{\sX_i}(D_\theta)$ where $i$ is chosen so that the divisor class $-D_\theta$ has image in $\Gamma_i$. 
 We let 
 \[ \Theta_{\Cox} \coloneq \{ \cO_{\Cox}(D_\theta) \st \theta \in M_\RR/M \} \subset \mathrm{Ob}(D_{\Cox}(X) ) \]
 be the Bondal-Thomsen collection in the Cox category.
The main result of \cite{ballard2025king} is that the direct sum of objects in $\Theta_{\Cox}$ is a tilting object in $D_{\Cox}(X)$, and, hence, a full strong exceptional collection when $X$ is projective.

We end this section by establishing notation for the mirror geometry that we will use going forward. 
We let $\LL_i = \LL_{\Sigma_i, \beta_i}$ be the FLTZ skeleton mirror to $\sX_i$ as defined in \eqref{eq:fltzdef} and $\stp_i = \partial_\infty \LL_i = \stp_{\Sigma_i, \beta_i}$.
Similarly, given a choice of $\tsX$ as above, we let $\stp_{\tsX} = \stp_{\widetilde{\Sigma}, \tilde{\beta}}$. 
Similarly to \eqref{eq:coxskeldef}, we let 
\[ \LL_{\Cox} = \bigcup_{i=1}^k \LL_i \]
so that  $\stp_{\Cox} = \partial_\infty \LL_{\Cox} = \bigcup_{i=1}^k \stp_i$. 
Note that for every $\theta \in M_\RR/M$, the Bondal-Thomsen Lagrangian $L_\theta$ defined in \zcref{def:btlagrangian} satisfies $\partial_\infty L_\theta \cap \stp_{\Cox} = \emptyset$.

\section{The Cox skeleton is the Bondal skeleton} \label{sec:skeleta}

\begin{figure}
    \begin{center}
    \begin{tikzpicture}[decoration=border]
    \begin{scope}[scale=3]

    \draw [thick, postaction={draw,decorate, black, decoration={border, amplitude=0.09cm, angle=90, segment length = .25cm}}]
         (0,1) -- (0,0) -- (4,0);
    \draw [thick, postaction={draw,decorate, black, decoration={border, amplitude=0.09cm, angle=90, segment length = .25cm}}]
         (0,1) -- (4,1) -- (4,0);
    \draw [thick, postaction={draw,decorate, black, decoration={border, amplitude=0.09cm, angle=270, segment length = .25cm}}]
        (0,1) -- (4,1);
    \draw [thick, postaction={draw,decorate, black, decoration={border, amplitude=0.09cm, angle=270, segment length = .25cm}}]
        (0,0) -- (4,0);
    \draw [thick, postaction={draw,decorate, black, decoration={border, amplitude=0.09cm, angle=90, segment length = .25cm}}]
        (1,1) -- (1,0);
    \draw [thick, postaction={draw,decorate, black, decoration={border, amplitude=0.09cm, angle=90, segment length = .25cm}}]
        (2,1) -- (2,0);
    \draw [thick, postaction={draw,decorate, black, decoration={border, amplitude=0.09cm, angle=90, segment length = .25cm}}]
        (3,1) -- (3,0);
    \draw [thick, postaction={draw,decorate, black, decoration={border, amplitude=0.09cm, angle=90, segment length = .25cm}}]
        (3,0) -- (4,0.33);
    \draw [thick, postaction={draw,decorate, black, decoration={border, amplitude=0.09cm, angle=90, segment length = .25cm}}]
        (2,0) -- (4,0.66);
    \draw [thick, postaction={draw,decorate, black, decoration={border, amplitude=0.09cm, angle=90, segment length = .25cm}}]
        (1,0) -- (4,1);
    \draw [thick, postaction={draw,decorate, black, decoration={border, amplitude=0.09cm, angle=90, segment length = .25cm}}]
        (0,0) -- (3,1);
    \draw [thick, postaction={draw,decorate, black, decoration={border, amplitude=0.09cm, angle=90, segment length = .25cm}}]
        (0,0.33) -- (2,1);
    \draw [thick, postaction={draw,decorate, black, decoration={border, amplitude=0.09cm, angle=90, segment length = .25cm}}]
        (0,0.66) -- (1,1);

    \node[label=left:{$\thetal_1$}] at (3.4,0.9) {$\bullet$};
    \draw[ultra thick, blue, fill, fill opacity= 0.2] 
        (4,1) -- (3,1) -- (0,0) -- (4,0) -- (4,1);
    \node[label=above:{\color{blue} $P_{\thetal_1}$}] at (3.6, 1) { };

    \begin{scope}[shift = {(1,-1.2)}]
        \draw [thick, postaction={draw,decorate, black, decoration={border, amplitude=0.09cm, angle=90, segment length = .25cm}}]
         (0,1) -- (0,0) -- (2,0);
    \draw [thick, postaction={draw,decorate, black, decoration={border, amplitude=0.09cm, angle=90, segment length = .25cm}}]
         (0,1) -- (2,1) -- (2,0);
    \draw [thick, postaction={draw,decorate, black, decoration={border, amplitude=0.09cm, angle=270, segment length = .25cm}}]
        (0,1) -- (2,1);
    \draw [thick, postaction={draw,decorate, black, decoration={border, amplitude=0.09cm, angle=270, segment length = .25cm}}]
        (0,0) -- (2,0);
    \draw [thick, postaction={draw,decorate, black, decoration={border, amplitude=0.09cm, angle=90, segment length = .25cm}}]
        (1,1) -- (1,0);
    \draw [thick, postaction={draw,decorate, black, decoration={border, amplitude=0.09cm, angle=90, segment length = .25cm}}]
        (1,0) -- (2,0.33);
    \draw [thick, postaction={draw,decorate, black, decoration={border, amplitude=0.09cm, angle=90, segment length = .25cm}}]
        (0,0) -- (2,0.66);
    \draw [thick, postaction={draw,decorate, black, decoration={border, amplitude=0.09cm, angle=90, segment length = .25cm}}]
        (0,0.33) -- (2,1);
    \draw [thick, postaction={draw,decorate, black, decoration={border, amplitude=0.09cm, angle=90, segment length = .25cm}}]
        (0,0.66) -- (1,1);

    \node[label=right:{$\thetal_2$}] at (1.5,0.38) {$\bullet$};
    \draw[ultra thick, blue, fill, fill opacity= 0.2] 
         (0,0) -- (2,0) -- (2,0.66) -- (0,0);
    \node[label=right:{\color{blue} $P_{\thetal_2}$}] at (2, 0.33) { };
    \end{scope}
    
    \end{scope}
    \end{tikzpicture}
    \end{center}
    \caption{Examples of $P_{\thetal}$ drawn on the periodic hyperplane arrangement on $M_\RR$ that lifts the Bondal stratification for the Hirzebruch surface of type three $\mathbb{F}_3$. Note that $D_{\theta_1}$ is nef on $\sX_1 = \mathbb{F}_3$ and $D_{\theta_2}$ is nef on $\sX_2 = \PP(1,1,3)$. Moreover, $\LL(P_{\thetal_1}) \subset \LL_1$ and $\LL(P_{\thetal_1}) \not \subset \LL_2$ while the opposite is true of $\LL(P_{\thetal_2})$.}
    \label{fig:polytopeexamples}
\end{figure}
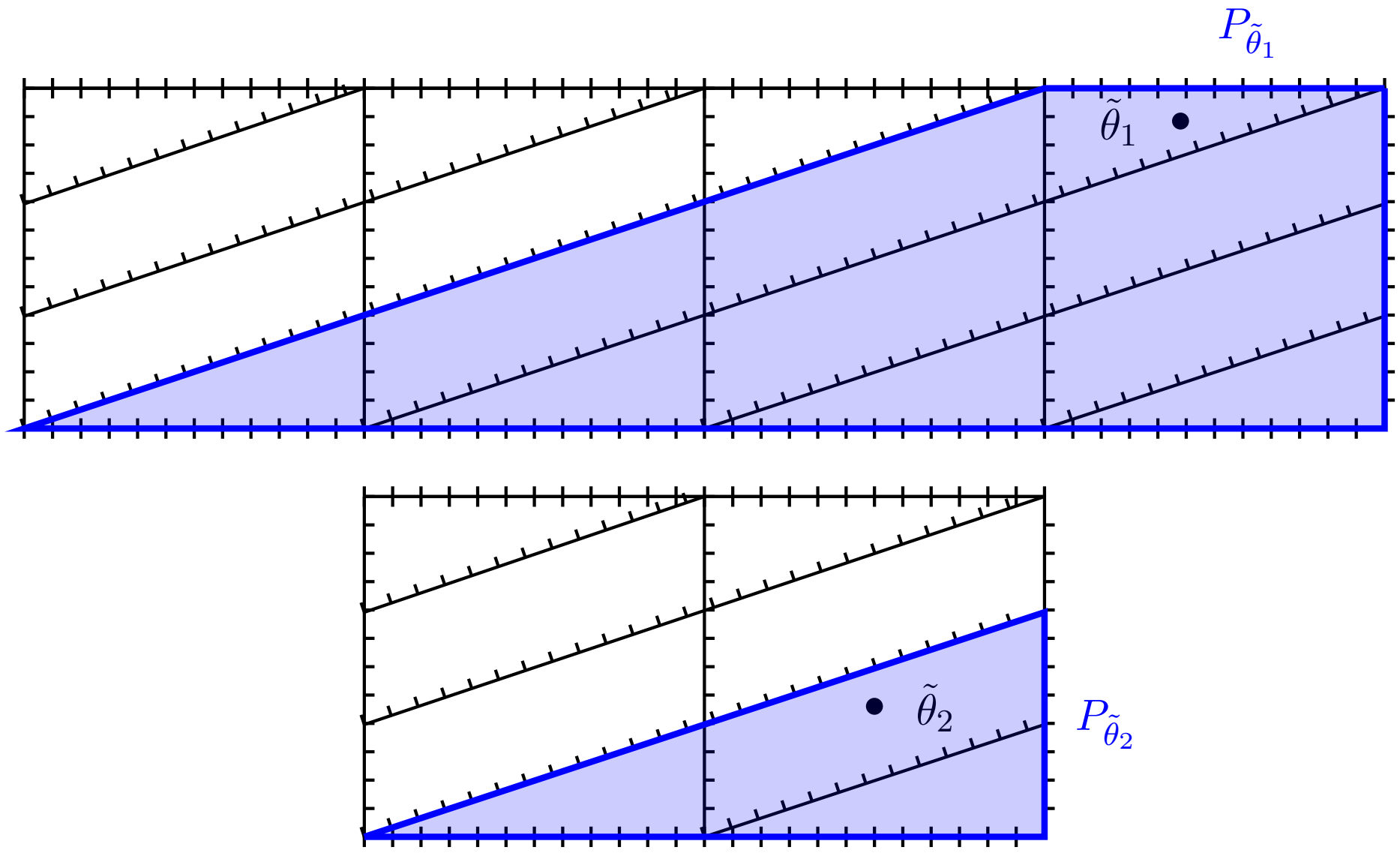

In this section, we give our first proof of \zcref{thm:main} by comparing various skeleta in the literature.
As in \zcref{subsec:coxbkg}, we fix a background semiprojective toric variety $X$ whose fan $\Sigma$ has rays $\Sigma(1)$. 
Given $\theta \in M_\RR/M$, we recall from \zcref{def:BT} that we have a line bundle $\cO_{X}(D_\theta)$ whose underlying divisor class is represented by
\begin{equation} \label{eq:thetadivisor} 
    \sum_{\rho \in \Sigma(1)} \lfloor - \langle \thetal, u_\rho \rangle \rfloor D_\rho
\end{equation}
for any lift $\thetal \in M_\RR$ of $\theta$. 
We also consider the polytope
\begin{equation} \label{eq:pthetadef} 
    P_{\thetal} = \{ k \in M_\RR \st \langle k, u_\rho \rangle \leq \lceil \langle \thetal, u_\rho \rangle \rceil \text{ for all } \rho \in \Sigma(1) \} 
\end{equation}
which depends only on $\theta$ up to translation by $m \in M$.
Note that $-P_{\thetal}$ is the section polytope for the negative of the toric divisor in \eqref{eq:thetadivisor}.
See \zcref{fig:polytopeexamples} for a few examples.

The Bondal skeleton is defined in \cite[Remark 5.16]{favero2025homotopy} as the union of the singular supports of exit sheaves with respect to the Bondal stratification of $M_\RR/M$. 
This skeleton also appears in \cite[Definition 2.6]{favero2023rouquier} where it is called a stratification skeleton.
Since these sheaves are supported on polytopes, we will take a moment to give a more elementary definition. 
Given a rational polytope $P$ in $M_\RR$, we let $\mathrm{Face}(P)$ be the set of faces of $P$, and for every $F \in \mathrm{Face}(P)$, we set $\sigma_F$ to be the outward normal cone of $F$.
Then, we define
\begin{equation} \label{eq:llp}
    \LL(P) = \bigcup_{F \in \mathrm{Face}(P)} p(F) \times \sigma_F \subset M_\RR/M \times N_\RR 
\end{equation}
where $p(F)$ is the image of $F$ under the projection $p \colon M_\RR \to M_\RR/M$.
Note that $\LL(P) = \LL(P + m)$ for $m \in M$. 
We will need to know that $\LL(P)$ is a component of the FLTZ skeleton when $-P$ is the section polytope of a nef divisor.
\begin{lem} \label{lem:nefpoly}
    If $-P$ is the section polytope of a nef divisor on $\sX_i$, then $\LL(P) \subseteq \LL_i$.
\end{lem}
\begin{proof} The claim is a slight strengthening of \cite[Proposition 6.2.5]{cox2011toric}, which analyzes the normal cones only at the vertices. We follow a similar strategy using properties of the support function.

Since $-P$ is the section polytope of a nef divisor on $\sX_i$, we have that 
\begin{equation} \label{eq:defP} 
    P = \{ k \in M_\RR \st \langle k, u_\rho \rangle \leq \sF(u_\rho) \text{ for all } \rho \in \Sigma_i(1) \} 
\end{equation}
where $\sF$ is a convex piecewise linear function on $\Sigma_i$.
Let $F$ be a face of $P$.
We claim that $\sigma_F = \{ u \in |\Sigma_i| \st \sF(u) = \langle k, u \rangle \}$ for any $k$ in the relative interior of $F$.

First note that for any $u \in |\Sigma_i|$, there exists a cone $\sigma \in \Sigma$ containing $u$ and hence $u = \sum_{\rho \in \sigma(1)} c_\rho u_\rho$ for $c_\rho \in \RR_{\geq 0}$. Then,
\[ \langle k , u \rangle = \sum_{\rho \in \sigma(1)} c_\rho \langle k, u _\rho \rangle \leq \sum_{\rho \in \sigma(1)} c_\rho \sF(u_\rho) = \sF(u) \]
where the middle inequality follows from \eqref{eq:defP} and that $k \in P$, and the final equality follows from the fact that $\sF$ is linear on $\sigma$. 

In the other direction, suppose that $u \in \sigma_F$. Then, let $J = \{ \rho \in \Sigma_i(1) \st \langle k, u_\rho \rangle = \sF(u_\rho) \}$. 
By the definition of $\sigma_F$, we can write $u = \sum_{\rho \in J} c_\rho u_\rho$ with $c_\rho \in \RR_{\geq 0}$. Then, we have
\[ \sF(u) \leq \sum_{\rho \in J} c_\rho \sF(u_\rho) = \sum_{\rho \in J} c_\rho \langle k, u_\rho \rangle = \langle k, u \rangle \]
by the convexity of $\sF$ and the definition of $J$. 

Now, we have that $\sigma_F = \{ u \in |\Sigma_i| \st \sF(u) = \langle k, u \rangle \}$ for any face $F$ of $P$ and any $k$ in its relative interior.
In particular, $\sigma_F$ is a domain of linearity of $\sF$ and hence a union of cones in $\Sigma_i$.
Finally, let $(k, u) \in \LL(P)$ where $k$ lies in the relative interior of a face $F$ of $P$, and we now know that there exists $\sigma \in \Sigma_i$ such that $u \in \sigma$ and $\sF(u)  = \langle k, u \rangle$ on $\sigma$.
In particular, $\sF(u_\rho) = \langle k, u_\rho \rangle \in \ZZ$ for all $\rho \in \sigma(1)$. 
That is, $(k, u) \in \LL_i$, and we conclude that $\LL(P) \subseteq \LL_i$. 
\end{proof}

\begin{rem} \label{rem:nefpolyss}
    As an alternative to the elementary argument above, \zcref{lem:nefpoly} also follows from (the stacky version of) \cite{zhou2019twisted}, or \cite{fang2011categorification, fang2014coherent} when the divisor is ample, by realizing that if $-P$ is the section polytope of a nef divisor $D$, then $\LL(P)$ is the singular support of the twisted polytope sheaf corresponding to $D$, which is, in fact, an honest polytope sheaf since $D$ is nef. 
    For the section polytope $P$ itself of a nef divisor on $\sX_i$, we have that a modification of $\LL(P)$, where $\sigma_F$ in \eqref{eq:llp} is replaced by the inward normal cone, is contained in $\LL_i$ by carrying out the proof of \zcref{lem:nefpoly} with signs reversed or by analyzing the polytope sheaf.    
    For a general $D$, $\LL(P)$ is not necessarily contained in $\LL_i$, and the twisted polytope sheaf can have much larger support than $P$.
\end{rem}

With the definition of $\LL(P)$ in \eqref{eq:llp} in hand, we can make the following definition.
\begin{definition}
    The Bondal skeleton is 
    \[ \LL_B = \bigcup_{\thetal \in M_\RR} \LL\left(P_{\thetal}\right)\]
    and the Bondal stop is $\stp_B = \partial_\infty \LL_B$. 
\end{definition}

We note again that $\LL\left(P_{\thetal +m}\right) = \LL\left(P_{\thetal}\right)$ for all $m \in M$, so the Bondal skeleton can be constructed by taking only one lift of each $\theta \in M_\RR/M$.
For a subset $\LL \subset T^*(M_\RR/M) = M_\RR/M \times N_\RR$, we write $-\LL$ to denote the result of negating all points of $\LL$ in the $N_\RR$ factor.
Now, we observe that $-\LL_B$ is exactly the skeleton defined in \cite[Remark 5.16]{favero2025homotopy}.

\begin{lem} \label{lem:fhskel}
   We have
   \[ - \LL_B = \bigcup_{\theta \in M_\RR/M} ss\left( \Exit_\theta \right) \]
   where $ss\left( \Exit_\theta \right)$ is the singular support of the exit sheaf at $\theta$. 
\end{lem}
\begin{proof} 
We will follow the notation for sheaf categories in \cite{favero2025homotopy}.
Let  
\[ i^L \colon Sh^\diamond(M_\mathbb R/M) \to Sh^\diamond_{S_\Theta}(M_\mathbb R/M) \]
be the left adjoint to the inclusion functor $i \colon Sh^\diamond_{S_\Theta}(M_\mathbb R/M)\hookrightarrow  Sh^\diamond(M_\mathbb R/M)$. The exit sheaf $\Exit_\theta$ under the convention of \cite{favero2025homotopy} can be identified with the projection to $M_\RR/ M$ of the following polytope sheaf
\[
\Exit_{\thetal}= i^L k_{B^\circ_{\eps, \thetal}} =k_{Q^\circ_{\thetal}}. 
\]
where $B^\circ_{\eps, \thetal}$ is a small open ball of radius $\eps$ around $\thetal$ and $Q^\circ_{\thetal}$ is the interior of the polytope $Q_\theta$ for any lift $\thetal \in M_\RR$ of $\theta$.
\begin{equation} \label{eq:qthetadef} 
Q_{\thetal} = \left\{ k \in M_\RR \st \langle k, u_\rho \rangle \geq \lceil \langle \thetal, u_\rho \rangle \rceil - 1 \text{ for all } \rho \in \Sigma(1) \right\}. 
\end{equation}
From this description, we obtain that $ss(\Exit_{\thetal}) = \LL\left( Q_{\thetal} \right)$, and we need to show that 
\begin{equation} \label{eq:exitaspolytope} 
    - \LL_B = \bigcup_{\thetal \in M_\RR} \LL\left( Q_{\thetal} \right). 
\end{equation}
We proceed by checking both inclusions.

First, suppose $\thetal \in M_\RR$ and $F$ is a face of $P_{\thetal}$. 
Let $(k,u) \in F \times (- \sigma_F) \subseteq -\LL_B$. 
By \zcref{lem:nefpoly}, there is an $i$ and a cone $\sigma \in \Sigma_i$ such that $u \in - \sigma$ and $\langle k, u_\rho \rangle = \lceil \langle \thetal, u_\rho \rangle \rceil$ for all $\rho \in \sigma(1)$. 
Let $\eps \in (0,1)$.
Since $\sigma$ is a simplicial cone, we can find $\thetal'$ such that $\langle \thetal', u_\rho \rangle = \lceil \langle \thetal, u_\rho \rangle \rceil + \eps$ for all $\rho \in \sigma(1)$. 
Then, we have
\[ \lceil \langle \thetal', u_\rho \rangle \rceil - 1 = \left\lceil \lceil \langle \thetal, u_\rho \rangle \rceil + \eps \right\rceil - 1 = \lceil \langle \thetal, u_\rho \rangle \rceil \]
for all $\rho \in \sigma(1)$. 
In particular, $\langle k, u_\rho \rangle = \lceil \langle \thetal', u_\rho \rangle \rceil - 1$ for all $\rho \in \sigma(1)$ so $k$ is contained in a face $F'$ of $Q_{\thetal'}$ with $u \in \sigma_{F'}$. 
That is, $(k, u) \in \LL\left(Q_{\thetal'}\right)$, and we conclude that $-\LL_B \subseteq \bigcup_{\thetal \in M_\RR} \LL\left( Q_{\thetal} \right) $. 

The other direction is similar. Suppose $\thetal \in M_\RR$ and $F$ is a face of $Q_{\thetal}$.
Let $(k, u) \in F \times \sigma_F \subseteq \LL\left(Q_{\thetal} \right)$.
Then, by the proof of \zcref{lem:nefpoly} with signs reversed (cf. \zcref{rem:nefpolyss}), there is an $i$ and a cone $\sigma \in \Sigma_i$ such that $u \in -\sigma$ and $\langle k, u_\rho \rangle = \lceil \langle \thetal, u_\rho \rangle \rceil -1$ for all $\rho \in \sigma(1)$. 
If we fix any $\eps \in (0,1)$, we can find $\thetal'$ such that $\langle \thetal', u_\rho \rangle = \lceil \langle \thetal, u_\rho \rangle \rceil- 1 - \eps$ for all $\rho \in \sigma(1)$ since $\sigma$ is a simplicial cone. 
As a result, $\langle k, u_\rho\rangle = \lceil \langle \thetal', u_\rho \rangle \rceil$ for all $\rho \in \sigma(1)$, and we deduce that $k$ is contained in a face $F'$ of $P_{\thetal'}$ such that $u \in -\sigma_{F'}$. 
That is, $(k, u) \in - \LL(P_{\thetal'})$, and we conclude that $\bigcup_{\thetal \in M_\RR} \LL\left( Q_{\thetal} \right) \subseteq -\LL_B$.
\end{proof}

\begin{thm} \label{thm:coxtobondalskel}
    We have a pre-triangulated equivalence 
    \[ D_{\Cox}^{\dg} (X) \simeq  \cW(T^*(M_\RR/M), \stp_B) .\]
\end{thm}
\begin{proof}
    By \cite[Theorem 1.1]{ganatra2024microlocal}, we have a quasi-equivalence
    \begin{equation} \label{eq:bondalgps} \Perf \cW(T^*(M_\RR/M), \stp_B) \simeq \mathrm{Sh}_{-\stp_B} (M_\RR/M)^c \end{equation}
where $\mathrm{Sh}_{-\stp_B} (M_\RR/M)^c$ is the subcategory of compact objects in the dg category of sheaves on $M_\RR/M$ with microsupport at infinity in $-\stp_B$. 
Note that we have made this quasi-equivalence covariant by negating the stop on the right side of \eqref{eq:bondalgps}; see \cite[Remark 1.2]{ganatra2024microlocal}.

By \cite[Corollaries 4.36 and 5.11]{favero2025homotopy} and \zcref{lem:fhskel}, we also have an equivalence of categories 
\begin{equation} \label{eq:fhequiv}
    \mathrm{Sh}_{-\stp_B} (M_\RR/M)^c \simeq D^{\dg}(A_\Theta)
\end{equation}  
where $D^{\dg}(A_\Theta)$ is the category of dg modules over 
\begin{equation} \label{eq:atheta}
A_\Theta = \mathrm{End}\left( \bigoplus \cO_{\Cox}(D_\theta) \right)
\end{equation}
which we recall is a dg algebra with trivial differential.
Since the direct sum of line bundles in $\Theta$ is a tilting bundle for the Cox category \cite[Theorem A]{ballard2025king}, we also have 
\begin{equation} \label{eq:BTatheta}
    D^{\dg} (A_\Theta) \simeq D_{\Cox}^{\dg}(X),
\end{equation}
and by chaining all these equivalences together, we obtain a quasi-equivalence
\[ \Perf \cW(T^*(M_\RR/M), \stp_B) \simeq D_{\Cox}^{\dg} (X). \]
    
To upgrade this Morita equivalence to a pre-triangulated equivalence, it is enough to show that the image of $\cW(T^*(M_\RR/M), \stp_B)$ in $D_{\Cox}^{\dg}(X)$ contains $\bigoplus \cO_{\Cox}(D_\theta)$ which generates (rather than split-generates) the latter. 
Indeed, it follows from the proof of \cite[Theorem 5.36]{ganatra2024microlocal} and stop removal that \eqref{eq:bondalgps} takes a Bondal--Thomsen Lagrangian $L_\theta$ at $\theta \in M_\RR/M$ to a shift of the co-representative of the stalk functor at $\theta$. 
Then, the proof of \cite[Lemma 2.11]{favero2023rouquier} shows that the stalk co-representatives are exit sheaves, and the identification \eqref{eq:fhequiv} is obtained by realizing $A_\Theta$ as the endomorphism algebra of the direct sum of these exit sheaves.
Thus, passing back through \eqref{eq:BTatheta} shows that $\bigoplus \cO_{\Cox}(D_\theta)$ is indeed the image of $\bigoplus L_\theta$ in $\cW(T^*(M_\RR/M), \stp_B)$.
\end{proof}

Now, our goal is to identify $\LL_B$ and $\LL_{\Cox}$.
While it is possible to do this directly, the proof will be more efficient if we introduce yet another skeleton.
We let 
\[ \LL_{\Sigma(1)} = \bigcup_{\rho \in \Sigma(1)} \rho^\perp \times \rho \subset M_\RR/M \times N_\RR \]
be the skeleton obtained by taking the partial conormals to the hyperplanes in the Bondal stratification. 
\begin{definition} \label{def:convexskel}
    The convex hull skeleton is
    \[ \LL_{\Sigma(1)}^c = \bigcup_{\theta \in M_\RR/M}  \conv \left( \LL_{\Sigma(1)} \cap T^*_\theta(M_\RR/M) \right) \]
    where $\mathrm{conv}$ denotes the convex hull in the vector space $T^*_\theta (M_\RR/M) = N_\RR$. 
\end{definition}

Now, we show that the convex hull skeleton is simply another way of describing $\LL_B$ and $\LL_{\Cox}$. 

\begin{prop} \label{prop:equalityofskeleta}
We have
\[ \LL_{\Cox} = \LL_{\Sigma(1)}^c = \LL_B \]    
\end{prop}
\begin{proof}
    The inclusion $\LL_{\Cox} \subseteq \LL_{\Sigma(1)}^c$ is immediate as each $\LL_i \cap T_\theta^*(M_\RR/M)$ is a convex cone in $N_\RR$ by definition. 

    Now, we will show that $\LL_{\Sigma(1)}^c \subseteq \LL_B$.
    Let $\theta \in M_\RR/M$. 
    We claim that 
    \[ \conv \left( \LL_{\Sigma(1)} \cap T^*_{\theta}(M_\RR/M) \right) \subseteq p\left(F_{\thetal} \right) \times \sigma_{F_{\thetal}} \subseteq \LL(P_{\thetal}) \]
    where $F_{\thetal}$ is the minimal face of $P_{\thetal}$ containing a lift $\thetal \in M_\RR$ of $\theta$.
    The desired inclusion of skeleta follows immediately from this claim. 
    To verify the claim, we first observe that since $F_{\thetal}$ is the minimal face of $P_{\thetal}$ containing $\thetal$, $p\left(F_{\thetal}\right) \subseteq \rho^\perp$ is equivalent to $\theta \in \rho^\perp$. 
    Therefore, 
    \[ \LL_{\Sigma(1)} \cap T^*_{\theta}(M_\RR/M) = \bigcup_{\rho \in \Sigma(1) \text{ and } p\left(F_{\thetal}\right) \subseteq \rho^\perp} \{ \theta \} \times \rho .\]
    However, $\sigma_{F_{\thetal}}$ contains all $\rho$ such that $p\left(F_{\thetal}\right) \subseteq \rho^\perp$ by definition. 
    Moreover, $\sigma_{F_{\thetal}}$ is convex and thus also contains the convex hull of all $\rho$ such that $p\left(F_{\thetal}\right) \subseteq \rho^\perp$ as claimed.
    
    Finally, we conclude by showing that $\LL_B \subseteq \LL_{\Cox}$. 
    It is enough to show that for every $\theta \in M_\RR/M$, there is an $i$ such that $\LL\left(P_{\thetal}\right) \subseteq \LL_i$. 
    However, since $-D_\theta$ is effective, we know that there is an $i$ such that $-D_\theta$ is nef on $\sX_i$ and hence $\LL\left(P_{\thetal}\right) \subseteq \LL_i$ by \zcref{lem:nefpoly}.
\end{proof}

Putting these together, we obtain our first proof of \zcref{thm:main}. Namely, \zcref{thm:main} follows immediately from combining \zcref{thm:coxtobondalskel} and \zcref{prop:equalityofskeleta}. 

\begin{remark}
    Let $G \subset GL(N)$ be the subgroup of lattice maps that permute the set $\Sigma(1)$. 
    The equality $\LL_{\Cox} = \LL^c_{\Sigma(1)}$ makes it clear that if $\phi_g$ is the symplectomorphism of $T^*(M_\RR/M)$ corresponding to any $g \in G$, then $\phi_g(\LL_{\Cox}) = \LL_{\Cox}$. 
    As a consequence, $G$ acts on $\cW(T^*(M_\RR/M), \stp_{\Cox})$ and it is easy to check that $g(L_\theta) = L_{g_* \theta}$ for any $\theta \in M_\RR/M$ where $g_*$ is the dual to $g^{-1}$.
    That is, we obtain the symplectic mirror of the $G$ action on $D_{\Cox}(X)$ that permutes the Bondal-Thomsen collection described in \cite{erman2025geometric}.
\end{remark}

\section{The Cox stop and the category generated by pullbacks} \label{sec:pullback}

In this section, we undertake our second approach to \zcref{thm:main}.
Following the definition of $D_{\Cox}$ in \zcref{def:coxcategory}, we choose a smooth toric DM stack $\tsX$ with proper birational toric morphisms $\pi_i \colon \tsX \to \sX_i$. 
Further, we let $\stp_{\tsX}$ be the FLTZ stop mirror to $\tsX$. 
We will show that under toric HMS, $D_{\Cox}$ is naturally identified with $\cW(T^*(M_\RR/M), \stp_{\Cox})$ in $\cW\left(T^*(M_\RR/M), \stp_{\tsX}\right)$ where the embedding comes from \zcref{app:adjoint}.

First, we will understand the stop removal functor and its partial adjoint under toric HMS. 
Let $(\Sigma', \beta')$ is a stacky refinement of $(\Sigma, \beta)$ inducing a toric morphism $\pi \colon \sX_{\Sigma',\beta'} \to \sX_{\Sigma, \beta}$.
We then have $\stp_{\Sigma, \beta} \subseteq \stp_{\Sigma', \beta'}$ and thus a stop removal functor $r \colon \cW(T^*(M_\RR/M), \stp_{\Sigma',\beta'}) \to \cW(T^*(M_\RR/M), \stp_{\Sigma,\beta})$ and a partial adjoint $w \colon \cW(T^*(M_\RR/M), \stp_{\Sigma',\beta'})_{\rightsquigarrow \stp_{\Sigma, \beta}} \to \cW(T^*(M_\RR/M), \stp_{\Sigma',\beta'})$ by \zcref{prop:adjexists} (see also \zcref{def:wrapawayg}). 
In fact, the partial adjoint can be extended to the entire category in this setting.

\begin{lemma} \label{lem:forwardwrapgeneration}
    The category $\cW(T^*(M_\RR/M), \stp_{\Sigma, \beta})$ is generated by exact cylindrical Lagrangians admitting a wrapping to $\stp_{\Sigma, \beta}$ avoiding $\stp_{\Sigma',\beta'}$. 
    In particular, there is a fully faithful adjoint
    \[ w \colon \Tw \cW(T^*(M_\RR/M), \stp_{\Sigma, \beta}) \to \Tw \cW(T^*(M_\RR/M), \stp_{\Sigma',\beta'}) \]
    to the stop removal functor on pre-triangulated closures.
\end{lemma}
\begin{proof}
We will exhibit a generating set of Lagrangians admitting a wrapping to $\stp_{\Sigma, \beta}$ avoiding $\stp_{\Sigma',\beta'}$.
From that, we obtain $\Tw \cW(T^*(M_\RR/M), \stp_{\Sigma',\beta'})_{\rightsquigarrow \stp_{\Sigma, \beta}} \cong \Tw \cW(T^*(M_\RR/M), \stp_{\Sigma, \beta})$ and the rest of our claims follow from functoriality of taking pre-triangulated closures.

For every support function $\sF \in \mathrm{SF}(\Sigma, \beta)$, any pushoff function $\sG$ for $\Sigma$ (\zcref{def:plpush}), and small $a, \eps > 0$, we have a tropical Lagrangian section $L^a_\eps(\sF)$ from \zcref{def:troplagsection} that satisfies $\partial_\infty L^a_\eps(\sF) \cap \stp_{\Sigma, \beta} = \emptyset$. 
These Lagrangians are shown to generate $\cW(T^*(M_\RR/M), \stp_{\Sigma, \beta})$ in the proof of Proposition A.8 in \cite{barbieri2026monodromy}. 
Moreover, \cite[Proposition A.6]{barbieri2026monodromy} shows that taking $a,\eps$ to $0$ gives a cofinal wrapping of $L^a_{\eps}(\sF)$ in $(T^*(M_\RR/M), \stp_{\Sigma, \beta})$.

Thus, it remains only to check that $\partial_\infty L^{a, \eps}_{cyl}(\sF)$ does not intersect $\stp_{\Sigma',\beta'}$ for small $a, \eps$. 
This is also nearly immediate since $\sF$ is a support function on $(\Sigma',\beta')$ as well.
We only need to check that if $\sG$ is a pushoff function for $\Sigma$, then it is also a pushoff function for $\Sigma'$. 
First, $\sG$ is piecewise linear on $\Sigma'$ since $\Sigma'$ refines $\Sigma$.
Moreover, for all $\rho \in \Sigma'(1)$, there is a cone $\sigma \in \Sigma$ containing $\rho$ in its relative interior so we can write $u_\rho = \sum_{\alpha \in \sigma(1)} c_\alpha u_\alpha$ with $c_\alpha \in \RR_{>0}$. 
Thus, we find that 
\[ \sG(u_\rho) = \sum_{\alpha \in \Sigma(1)} c_\alpha \sG(u_\alpha) > 0 \]
for all $\rho \in \Sigma'(1)$ showing that $\sG$ is indeed a pushoff function for $\Sigma'$. 
\end{proof}

 \begin{rem}
    We note that when $(\Sigma',\beta')$ is not a stacky refinement of $(\Sigma, \beta)$, \zcref{lem:forwardwrapgeneration} might fail to hold even if $\stp_{\Sigma, \beta} \subseteq \stp_{\Sigma',\beta'}$. 
    For a simple example, we can let $\Sigma$ be the (non-stacky) fan of $\mathbb{A}^1$ and $\Sigma'$ be the fan of $\PP^1$.
    Then, $\cW(T^*(M_\RR/M), \stp_{\Sigma'})_{\rightsquigarrow \stp_{\Sigma}}$ is proper and does not generate $\cW(T^*(M_\RR/M), \stp_{\Sigma'})$.
    In this case, stop removal is mirror to pullback along the inclusion.
    Thus, existence of only a partial adjoint should be expected as the pushforward of a coherent sheaf (e.g., the structure sheaf) is not necessarily coherent.
\end{rem}

We now show that stop removal and its adjoint $w$ correspond under toric HMS to dg lifts of $\pi_*$ and $\pi^*$, respectively. 
Recall that we have set notation for the toric HMS functor in \eqref{eq:torichms}.

\begin{lemma} \label{lem:stopremovemirror}
    If $\pi \colon \sX_{\Sigma', \beta'} \to \sX_{\Sigma,\beta}$ is a toric morphism of smooth semiprojective toric Deligne-Mumford stacks induced by a stacky refinement of fans, then there exists a quasi-equivalence $\Phi_{\Sigma,\beta}$ such that the diagrams
    \[
    \begin{tikzcd}
    \Tw \cW(T^*(M_\RR/M), \stp_{\Sigma', \beta'}) \arrow{r}{\Psi_{\Sigma',\beta'}} & D^{\dg}(\sX_{\Sigma',\beta'}) &[-20 pt] & \Tw \cW(T^*(M_\RR/M), \stp_{\Sigma', \beta'}) \arrow{r}{\Psi_{\Sigma',\beta'}} \arrow{d}{r} & D^{\dg}(\sX_{\Sigma',\beta'}) \arrow{d}{\pi_*} \\
    \Tw \cW(T^*(M_\RR/M), \stp_{\Sigma, \beta}) \arrow{r}{\Phi_{\Sigma,\beta}} \arrow{u}{w}& D^{\dg}(\sX_{\Sigma,\beta}) \arrow{u}{\pi^*} & & \Tw \cW(T^*(M_\RR/M), \stp_{\Sigma, \beta}) \arrow{r}{\Phi_{\Sigma,\beta}} & D^{\dg}(\sX_{\Sigma,\beta})
    \end{tikzcd}
    \]
    commute up to natural quasi-isomorphism and $\Phi_{\Sigma,\beta}(L(\sF)) = \cO_{\sX_{\Sigma,\beta}}(\sF)$ for all $\sF \in \mathrm{SF}(\Sigma,\beta)$.
\end{lemma}
\begin{proof}
    We set $\Phi_{\Sigma,\beta} = \pi_* \circ \Psi_{\Sigma',\beta'} \circ w$. 
    We first observe that if $\sF \in \mathrm{SF}(\Sigma, \beta)$, then 
    \begin{equation} \label{eq:phiproof} 
    \Psi_{\Sigma',\beta'} \circ w( L(\sF)) = \Psi_{\Sigma',\beta'}(L(\sF)) = \cO_{\sX_{\Sigma',\beta'}}(\sF) = \pi^* \cO_{\sX_{\Sigma,\beta}}(\sF). 
    \end{equation}
    Since the $L(\sF)$ for $\sF \in \mathrm{SF}(\Sigma, \beta)$ generate $\cW(T^*(M_\RR/M), \stp_{\Sigma, \beta})$, we deduce that the image of $\Psi_{\Sigma',\beta'} \circ w$ is contained in the image of $\pi^*$.
    Since $\pi^* \circ \pi_*$ is naturally quasi-isomorphic to the identity on the image of $\pi^*$, we deduce that the left diagram commutes up to natural quasi-isomorphism. 
    By the same reasoning, we also obtain that $\pi_*$ is fully faithful on the image of $\Psi_{\Sigma',\beta'} \circ w$, and hence $\Phi_{\Sigma,\beta}$ is fully faithful. 

    Moreover, \eqref{eq:phiproof} implies that 
    \[ \Phi_{\Sigma,\beta} (L(\sF)) = \pi_* \pi^* \cO_{\sX_{\Sigma,\beta}}(\sF) = \cO_{\sX_{\Sigma,\beta}}(\sF) \]
    for any $\sF \in \mathrm{SF}(\Sigma, \beta)$. 
    That is, every line bundle on $\sX_{\Sigma,\beta}$ lies in the image of $\Phi_{\Sigma,\beta}$.
    Thus, $\Phi_{\Sigma, \beta}$ is a quasi-equivalence since line bundles generate $D^{\dg}(\sX_{\Sigma,\beta})$. 

    Commutativity of the right square follows by taking adjoints. 
\end{proof}

\begin{remark} \label{rem:altstopmirrorproof}
    We expect that one can take $\Phi_{\Sigma, \beta}$ to be naturally equivalent to $ \Psi_{\Sigma, \beta}$ in \zcref{lem:stopremovemirror}, but we do not prove this. 
    In fact, we expect it is possible check this directly on the left diagram in \zcref{lem:stopremovemirror} with the explicit dg lift of $\pi^*$ hinted at in \zcref{subsec:toricbkg}. 
    After all, the construction of $\Psi_{\Sigma',\beta'}$ on the image of $w$ and the construction of $\Psi_{\Sigma,\beta}$ roughly involve passing to the Morse cohomology of the \emph{same} Hamiltonians and then interpreting that Morse theory topologically in terms of $\Sigma'$ and $\Sigma$, respectively.
    However, there are various choices made in the construction of $\Psi_{\Sigma,\beta}$ that are not immediately compatible with those for $\Psi_{\Sigma',\beta'}$ and would need to be worked out carefully to turn this remark into a rigorous proof.
\end{remark}

Going forward, we set $\Phi_i = \Phi_{\Sigma_i, \beta_i}$ to be the functors guaranteed to exist by \zcref{lem:stopremovemirror} for the toric morphisms $\pi_i \colon \tsX \to \sX_i$.  
With this understanding of the stop removal and its adjoint under toric HMS, we now return to the Cox category and its mirror.
First, we have functors
\[ \tilde{w}_i \colon \Tw \cW(T^*(M_\RR/M), \stp_i) \to \Tw \cW(T^*(M_\RR/M) , \stp_{\tsX}) \]
from \zcref{lem:forwardwrapgeneration} that are adjoint to the stop removal functors. 
In fact, since $\stp_{\Cox} \subseteq \stp_{\tsX}$, it also follows from \zcref{lem:forwardwrapgeneration} that $\cW(T^*(M_\RR/M), \stp_{\Cox})_{\rightsquigarrow \stp_i}$ generates $\cW(T^*(M_\RR/M), \stp_i)$ for every $i$ and that we have fully faithful adjoints
\[ w_i \colon \Tw \cW(T^*(M_\RR/M), \stp_i) \to \Tw \cW(T^*(M_\RR/M) , \stp_{\Cox}) \]
to stop removal.
Now, the main geometric fact that we will use to identify $\Tw \cW(T^*(M_\RR/M) , \stp_{\Cox})$ with $D^{\dg}_{\Cox}$ in this section is the following.

\begin{lemma} \label{lem:nefpulltocox}
    For every $\theta \in M_\RR/M$, the Bondal-Thomsen Lagrangian $L_\theta$ is quasi-isomorphic to $w_i(L_\theta)$ in $\cW(T^*(M_\RR/M), \stp_{\Cox})$ where $i$ is such that $-D_\theta$ has image in $\Gamma_i$. 
    In particular, the images of the $w_j$ generate $\cW(T^*(M_\RR/M), \stp_{\Cox})$.
\end{lemma}
\begin{proof} 
    First, we recall that \zcref{prop:BTlagrangianisotopy} shows that $L_\theta$ and $L(\sF_j)$ are quasi-isomorphic in $\cW(T^*(M_\RR/M), \stp_j)$ for all $j = 1, \hdots, k$ where $\sF_j$ is a support function for $D_\theta$ on $\Sigma_j$.
    In addition, the proof of \zcref{lem:forwardwrapgeneration} implies that $w_j(L(\sF_j)) = L(\sF_j)$ since $L(\sF_j) \in \cW(T^*(M_\RR/M), \stp_{\Cox})_{\rightsquigarrow\stp_j}$. 
    Combining those two facts, we obtain that $w_j(L_\theta)$ is quasi-isomorphic to $L(\sF_j)$ in $\cW(T^*(M_\RR/M), \stp_{\Cox})$ for all $j = 1, \hdots k$. 

    Now, we are left to address the more subtle point that $L(\sF_i)$ is quasi-isomorphic to $L_\theta$ in $\cW(T^*(M_\RR/M), \stp_{\Cox})$ when $-D_\theta$ has image in $\Gamma_i$.
    To do so, we will produce a Hamiltonian isotopy of cylindrical exact Lagrangians in $(T^*(M_\RR/M), \stp_{\Cox})$ between $L(\sF_i)$ and $L_\theta$. 
    To carry out the argument precisely, we lift to $T^*M_\RR$ and let $\tilde{L}_\theta = \mathrm{graph}(df)$ be exactly as in the proof of \zcref{prop:BTlagrangianisotopy}.
    For all $j$, we let $H_j = H^{\sF_j - a \sG,g}$ be the Hamiltonian whose graph in $T^*M_\RR$ is a lift of $L(\sF_j)$ by \zcref{def:troplagsection} for some common choice of $g(r)$.
    Note that we can choose the same pushoff function $\sG$ for all $j$ since we are working relative to $\stp_{\Cox} \subseteq \stp_{\tsX}$. 
    Further, we let $\tilde{\stp}_{\Cox}$ be the preimage of $\stp_{\Cox}$ in $\partial_\infty T^*M_\RR$. 
    To set up notation further, we set $U^\eps_{\rho, j}$ to be the cone defined  by \eqref{eq:openstarcone} for each $j$ and $\rho \in \Sigma_j(1)$, and we let $\tilde{U}^\eps_{\rho, j}$ be the set defined in the same fashion for $\rho \in \widetilde{\Sigma}(1)$. 

    As in the proof of \zcref{prop:BTlagrangianisotopy}, we want to show that the boundary at infinity of the linear isotopy
    \begin{equation} \label{eq:linearcoxisotopy}
        \partial_\infty \left( \mathrm{graph}(t dH_i + (1-t) df) \right)
    \end{equation}
    avoids $\tilde{\stp}_{\Cox}$ for all $t \in [0,1]$. 
    However, the argument is more subtle due to the fact that $\sF_i$ is not necessarily piecewise-linear on all $\Sigma_j$.
    The key observation is that for all $j$ and $u \in |\Sigma_j| = |\Sigma_i|$, we have 
    \begin{equation} \label{eq:chamberconsequence}
        \langle \thetal, u \rangle \leq \sF_i(u) \leq \sF_j(u)
    \end{equation}
    for the lift $\thetal \in M_\RR$ of $\theta$ corresponding to our chosen support functions.
    The first inequality in \eqref{eq:chamberconsequence} follows from $\sF_i(u_\rho) = \lceil \langle \thetal, u_\rho \rangle \rceil$ for all $\rho \in \Sigma_i(1)$ and writing $u$ as a positive linear combination of the $u_\rho$ that span a cone of $\Sigma_i$ containing $u$. 
    The second inequality is in the proof of \cite[Proposition 4.2]{ballard2025king}. 

   First, we will work relative to the larger stop $\tilde{\stp}_{\tsX}$, which is the preimage of $\stp_{\tsX}$ in $\partial_\infty (T^* M_\RR)$. 
    Since $\sF_i$ and $\sG$ are piecewise linear functions on $\widetilde{\Sigma}$, we obtain from \eqref{eq:closetostop}, that 
    \[ \left| dH_i (u_\alpha) - \sF_i(u_\alpha) + a \sG(u_\alpha) \right| \leq \eps C_{\sF_i, \sG} \]
    in the complement of a compact subset of $\tilde{U}^\eps_{\alpha}$ for all $\alpha \in \widetilde{\Sigma}(1)$. 
    That is, $dH_i(u_\alpha)$ is uniformly close to $\sF_i(u_\alpha) - a \sG(u_\alpha) \geq \langle \thetal, u_\alpha \rangle - a \sG(u_\alpha)$ using \eqref{eq:chamberconsequence}. 
    In particular, we obtain that 
    \[
    \frac{  \left\lceil \tilde{b}_\alpha \langle \thetal, u_\alpha \rangle \right\rceil -1}{\tilde{b}_\alpha} < dH_i(u_\alpha)
    \]
    outside of a compact subset of $\tilde{U}^\eps_{\alpha}$ for all $\alpha \in \widetilde{\Sigma}(1)$ and small $a, \eps > 0$.
    Since the same bounds hold for $df$ by \eqref{eq:lthetaestimate}, if \eqref{eq:linearcoxisotopy} intersects $\tilde{\stp}_{\tsX}$ at a point $(m,u)$, we have 
    \[ \left\lceil \tilde{b}_\alpha \langle \thetal, u_\alpha \rangle \right\rceil -1 < \tilde{b}_\alpha \langle m, u_\alpha \rangle \in \ZZ \]
    for all $\alpha \in \widetilde{\Sigma}(1)$ such that $u \in \tilde{U}_{\alpha}^\eps$. It follows that 
    \begin{equation} \label{eq:thetatsxbound} 
        \langle \thetal, u_\alpha \rangle \leq  \langle m, u_\alpha \rangle 
    \end{equation}
    for all $\alpha \in \widetilde{\Sigma}(1)$ such that $u \in \tilde{U}_{\alpha}^\eps$.
    Now suppose further that $(m,u) \in \tilde{\stp}_{\Cox}$ so that there is a $j$ and $\sigma \in \Sigma_j$ with $u$ in the relative interior of $\sigma$ and $\langle m, u_\rho \rangle \in \ZZ$ for all $\rho \in \sigma(1)$. 
    Note that $u \in \tilde{U}^\eps_\alpha$ implies that $u_\alpha \in \sigma$. 
    In particular, we can write $u_\alpha = \sum_{\rho \in \sigma(1)} c_\rho u_\rho$ and $c_\rho \in \RR_{\geq 0}$ for any $\alpha$ with $u \in \tilde{U}^\eps_\alpha$.
    Then $c_\rho \neq 0$ implies that $\tilde{U}_\alpha^\eps \subseteq U_{\rho, j}^\eps$.
    We can deduce from \eqref{eq:thetatsxbound} that there is a $\rho \in \sigma(1)\subseteq \Sigma_j(1)$ such that $u \in U_{\rho, j}^\eps$ and $\langle \thetal, u_\rho \rangle \leq \langle m, u_\rho \rangle$.
    Since $\langle m, u_\rho \rangle \in \ZZ$, we see that in fact $\lceil \langle \thetal, u_\rho \rangle \rceil \leq \langle m, u_\rho \rangle$.
    Thus, to deduce that \eqref{eq:linearcoxisotopy} does not intersect $\tilde{\stp}_{\Cox}$, we conclude that it is enough to show that for all $j$ and $\rho \in \Sigma_j(1)$ that
    \begin{equation} \label{eq:Hirightbound} 
    dH_i(u_\rho) <  \lceil \langle \thetal, u_\rho \rangle \rceil
    \end{equation} 
    in the complement of a compact subset of $U_{\rho,j}^{\eps}$ for small $\eps > 0$ since the same bound holds for $df$ by \eqref{eq:lthetaestimate}. 

    Now, we prove this claim using the right inequality of \eqref{eq:chamberconsequence}. 
    The proof of \zcref{prop:BTlagrangianisotopy} shows that this estimate holds for $H_j$. 
    Moreover, we have
    \begin{equation} \label{eq:HiHjestimate}
    d(H_j-H_i)_u (u_\rho) = \int_{N_\RR} \left[ d(\sF_j-\sF_i)_{u - g(r)x} (u_\rho) - \frac{g'(r)}{r} d(\sF_j - \sF_i)_{u-g(r)x}(x) u \cdot u_\rho \right] \eta(x) \, dx 
    \end{equation}
    for all $u \in |\Sigma_j|$ using \eqref{eq:convolvederivative}. 
    For the second term of \eqref{eq:HiHjestimate}, we calculate as in the proof of Lemma 3.1 of \cite{hanlon2022aspects} to get
    \begin{align*}
        \left| \int_{N_\RR} \frac{g'(r)}{r} d(\sF_j - \sF_i)_{u-g(r)x}(x) u \cdot u_\rho \eta(x) \, dx \right| &\leq \eps \int_{N_\RR} \left| d(\sF_j - \sF_i)_{u-g(r)x}(x) \right|  |u_\rho| \eta(x) \, dx \\
        &\leq \eps | u_\rho | \max_{\sigma \in \Sigma_j, \tau \in \Sigma_i} \left| d(\sF_j - \sF_i)|_{\sigma \cap \tau} \right| 
    \end{align*} 
    outside of a compact set. 
    In particular, this term uniformly goes to zero at infinity as $\eps \to 0$. 
    For the first term in \eqref{eq:HiHjestimate}, we have $u - g(r)x$ lies in a cone of $\sigma \in \Sigma_j$ with $\rho \in \sigma(1)$ for $u$ in the complement of a compact subset of $U^\eps_{\rho,j}$.
    Moreover, $u-g(r)x$ lies in some cone $\tau \in \Sigma_i$ where $\sF_i(\cdot) = \langle m_\tau, \cdot \rangle$ for some $m_\tau \in M_{\mathbb{Q}}$. 
    However, convexity of $\sF_i$ implies that $\sF_i(u_\rho) \geq \langle m_\tau, u_\rho \rangle$ as in \cite[Lemma 6.1.5]{cox2011toric}.
    Therefore, for $u$ in the complement of a compact subset of $U^\eps_{\rho,j}$, we have 
    \[ d(\sF_j-\sF_i)_{u - g(r)x} (u_\rho) = \sF_j(u_\rho) - \langle m_\tau , u_\rho \rangle \geq \sF_j(u_\rho) - \sF_i(u_\rho) \geq 0 \]
    by \eqref{eq:chamberconsequence}. 
    Combining this with our earlier estimate of the second term in \eqref{eq:HiHjestimate}, we deduce \eqref{eq:Hirightbound} outside of a compact subset of $U^\eps_{\rho,j}$ for all $j$, $\rho \in \Sigma_j(1)$, and small $\eps > 0$.
    
    Putting all of that together, we conclude that $L(\sF_i) \simeq w_i(L_\theta)$ is quasi-isomorphic to $L_\theta$ in $\cW(T^*(M_\RR/M), \stp_{\Cox})$ as needed. 
    The final claim of the lemma follows from the fact that the $L_\theta$ generate $\cW(T^*(M_\RR/M), \stp_{\Cox})$ by \cite[Proposition 5.22 and Remark 5.23]{ganatra2024microlocal}. 
\end{proof}

\begin{figure}
    \begin{center}
    \begin{tikzpicture}[decoration=border]
     \begin{scope}[scale=3]

    \draw [thick, postaction={draw,decorate, black, decoration={border, amplitude=0.09cm, angle=90, segment length = .25cm}}]
         (0,1) -- (0,0) -- (1,0);
    \draw [thick, postaction={draw,decorate, black, decoration={border, amplitude=0.09cm, angle=90, segment length = .25cm}}]
         (0,1) -- (1,1) -- (1,0);
    \draw [thick, postaction={draw,decorate, black, decoration={border, amplitude=0.09cm, angle=270, segment length = .25cm}}]
         (0,0) -- (1,0);
    \draw [thick, postaction={draw,decorate, black, decoration={border, amplitude=0.09cm, angle=270, segment length = .25cm}}]
         (0,1) -- (1,1);
    \draw [thick, postaction={draw,decorate, black, decoration={border, amplitude=0.09cm, angle=90, segment length = .25cm}}]
        (0,0) -- (1,0.33);
    \draw [thick, postaction={draw,decorate, black, decoration={border, amplitude=0.09cm, angle=90, segment length = .25cm}}]
        (0,0.33) -- (1,0.67);
    \draw [thick, postaction={draw,decorate, black, decoration={border, amplitude=0.09cm, angle=90, segment length = .25cm}}]
        (0,0.67) -- (1,1);

    \foreach \i in {0,...,9}
    {
        \pgfmathtruncatemacro{\y}{36*\i}
        \draw[thick] (0,0)-- (\y:.05) ;
    }
    \begin{scope}[shift = {(0,0.33)}]
    \foreach \i in {0,...,6}
    {
        \pgfmathtruncatemacro{\y}{18*\i}
        \draw[thick] (0,0)-- (\y:.05) ;
    }
    \end{scope}
    \begin{scope}[shift = {(0,0.66)}]
    \foreach \i in {0,...,6}
    {
        \pgfmathtruncatemacro{\y}{18*\i}
        \draw[thick] (0,0)-- (\y:.05) ;
    }
    \end{scope}
    
    \draw[thick, blue, fill, fill opacity = 0.2, postaction={draw,decorate, blue, decoration={border, amplitude=0.09cm, angle=90, segment length = .25cm}}] (0.75, 0.42) circle (0.08); 
     \node[label=left:{$\theta$}] at (0.75,0.42) {$\bullet$};

    \begin{scope}[shift = {(0.25,-1.2)}]

    \begin{scope}[scale=0.333, shift={(-0.8,3.6)}]
\draw[thick, blue, fill=blue!20] (3.2,-3.4) .. controls (3,-3.4) and (3,-3.1) .. (3.3,-3) .. controls (4.9,-2.5) and (8.3,-1.2) .. (9.5,-0.9) .. controls (8.3,-1.2) and (6.7,-1.2) .. (6.3,-0.9) .. controls (6.7,-1.2) and (6.6,-1.6) .. (6.6,-2.9) .. controls (6.6,-3.3) and (6.4,-3.4) .. (6.2,-3.4) .. controls (5.9,-3.4) and (3.5,-3.4) .. cycle;
\draw[ postaction={draw, thick, decorate, blue, decoration={border, amplitude=0.09cm, angle=90, segment length=.25cm}}]  (6.3,-0.9) .. controls (6.7,-1.2) and (6.6,-1.6) .. (6.6,-2.9) .. controls (6.6,-3.3) and (6.4,-3.4) .. (6.2,-3.4) .. controls (5.9,-3.4) and (3.5,-3.4) ..(3.2,-3.4) .. controls (3,-3.4) and (3,-3.1) .. (3.3,-3) .. controls (4.9,-2.5) and (8.3,-1.2) .. (9.5,-0.9) ;
\draw[postaction={draw, thick, decorate, blue , decoration={border, amplitude=0.09cm, angle=-90, segment length=.25cm}}]  (9.5,-0.9) .. controls (8.3,-1.2) and (6.7,-1.2) .. (6.3,-0.9) ;

\end{scope}
        \draw [thick, postaction={draw,decorate, black, decoration={border, amplitude=0.09cm, angle=90, segment length = .25cm}}]
         (0,1) -- (0,0) -- (3,0);
    \draw [thick, postaction={draw,decorate, black, decoration={border, amplitude=0.09cm, angle=90, segment length = .25cm}}]
         (0,1) -- (3,1) -- (3,0);
    \draw [thick, postaction={draw,decorate, black, decoration={border, amplitude=0.09cm, angle=270, segment length = .25cm}}]
        (0,1) -- (3,1);
    \draw [thick, postaction={draw,decorate, black, decoration={border, amplitude=0.09cm, angle=270, segment length = .25cm}}]
        (0,0) -- (3,0);
    \draw [thick, postaction={draw,decorate, black, decoration={border, amplitude=0.09cm, angle=90, segment length = .25cm}}]
        (1,1) -- (1,0);
    \draw [thick, postaction={draw,decorate, black, decoration={border, amplitude=0.09cm, angle=90, segment length = .25cm}}]
        (2,1) -- (2,0);
    
    \draw [thick, postaction={draw,decorate, black, decoration={border, amplitude=0.09cm, angle=90, segment length = .25cm}}]
        (2,0) -- (3,0.33);
    \draw [thick, postaction={draw,decorate, black, decoration={border, amplitude=0.09cm, angle=90, segment length = .25cm}}]
        (1,0) -- (3,0.66);
    \draw [thick, postaction={draw,decorate, black, decoration={border, amplitude=0.09cm, angle=90, segment length = .25cm}}]
        (0,0) -- (3,1);
    \draw [thick, postaction={draw,decorate, black, decoration={border, amplitude=0.09cm, angle=90, segment length = .25cm}}]
        (0,0.33) -- (2,1);
    \draw [thick, postaction={draw,decorate, black, decoration={border, amplitude=0.09cm, angle=90, segment length = .25cm}}]
        (0,0.66) -- (1,1);

     \foreach \i in {0,...,9}
    {
        \pgfmathtruncatemacro{\y}{36*\i}
        \draw[thick] (0,0)-- (\y:.05) ;
    }
    \begin{scope}[shift = {(0,0.33)}]
    \foreach \i in {0,...,6}
    {
        \pgfmathtruncatemacro{\y}{18*\i}
        \draw[thick] (0,0)-- (\y:.05) ;
    }
    \end{scope}
    \begin{scope}[shift = {(0,0.66)}]
    \foreach \i in {0,...,6}
    {
        \pgfmathtruncatemacro{\y}{18*\i}
        \draw[thick] (0,0)-- (\y:.05) ;
    }
    \end{scope}
    
    \begin{scope}[shift = {(1,0)}]
     \foreach \i in {0,...,9}
    {
        \pgfmathtruncatemacro{\y}{36*\i}
        \draw[thick] (0,0)-- (\y:.05) ;
    }
    \begin{scope}[shift = {(0,0.33)}]
    \foreach \i in {0,...,6}
    {
        \pgfmathtruncatemacro{\y}{18*\i}
        \draw[thick] (0,0)-- (\y:.05) ;
    }
    \end{scope}
    \begin{scope}[shift = {(0,0.66)}]
    \foreach \i in {0,...,6}
    {
        \pgfmathtruncatemacro{\y}{18*\i}
        \draw[thick] (0,0)-- (\y:.05) ;
    }
    \end{scope}
    \end{scope}

    \begin{scope}[shift = {(2,0)}]
     \foreach \i in {0,...,9}
    {
        \pgfmathtruncatemacro{\y}{36*\i}
        \draw[thick] (0,0)-- (\y:.05) ;
    }
    \begin{scope}[shift = {(0,0.33)}]
    \foreach \i in {0,...,6}
    {
        \pgfmathtruncatemacro{\y}{18*\i}
        \draw[thick] (0,0)-- (\y:.05) ;
    }
    \end{scope}
    \begin{scope}[shift = {(0,0.66)}]
    \foreach \i in {0,...,6}
    {
        \pgfmathtruncatemacro{\y}{18*\i}
        \draw[thick] (0,0)-- (\y:.05) ;
    }
    \end{scope}
    \end{scope}
     
     \node[label=left:{$\theta$}] at (1.75,0.4) {$\bullet$};

    \end{scope}

    \begin{scope}[shift = {(1.5,0)}]
        \draw [thick, postaction={draw,decorate, black, decoration={border, amplitude=0.09cm, angle=90, segment length = .25cm}}]
         (0,1) -- (0,0) -- (2,0);
    \draw [thick, postaction={draw,decorate, black, decoration={border, amplitude=0.09cm, angle=90, segment length = .25cm}}]
         (0,1) -- (2,1) -- (2,0);
    \draw [thick, postaction={draw,decorate, black, decoration={border, amplitude=0.09cm, angle=270, segment length = .25cm}}]
        (0,1) -- (2,1);
    \draw [thick, postaction={draw,decorate, black, decoration={border, amplitude=0.09cm, angle=270, segment length = .25cm}}]
        (0,0) -- (2,0);
    \draw [thick, postaction={draw,decorate, black, decoration={border, amplitude=0.09cm, angle=90, segment length = .25cm}}]
        (1,1) -- (1,0);
    \draw [thick, postaction={draw,decorate, black, decoration={border, amplitude=0.09cm, angle=90, segment length = .25cm}}]
        (1,0) -- (2,0.33);
    \draw [thick, postaction={draw,decorate, black, decoration={border, amplitude=0.09cm, angle=90, segment length = .25cm}}]
        (0,0) -- (2,0.66);
    \draw [thick, postaction={draw,decorate, black, decoration={border, amplitude=0.09cm, angle=90, segment length = .25cm}}]
        (0,0.33) -- (2,1);
    \draw [thick, postaction={draw,decorate, black, decoration={border, amplitude=0.09cm, angle=90, segment length = .25cm}}]
        (0,0.66) -- (1,1);

    \foreach \i in {0,...,9}
    {
        \pgfmathtruncatemacro{\y}{36*\i}
        \draw[thick] (0,0)-- (\y:.05) ;
    }
    \begin{scope}[shift = {(0,0.33)}]
    \foreach \i in {0,...,6}
    {
        \pgfmathtruncatemacro{\y}{18*\i}
        \draw[thick] (0,0)-- (\y:.05) ;
    }
    \end{scope}
    \begin{scope}[shift = {(0,0.66)}]
    \foreach \i in {0,...,6}
    {
        \pgfmathtruncatemacro{\y}{18*\i}
        \draw[thick] (0,0)-- (\y:.05) ;
    }
    \end{scope}
    
    \begin{scope}[shift={(1,0)}]
    \foreach \i in {0,...,9}
    {
        \pgfmathtruncatemacro{\y}{36*\i}
        \draw[thick] (0,0)-- (\y:.05) ;
    }
    \begin{scope}[shift = {(0,0.33)}]
    \foreach \i in {0,...,6}
    {
        \pgfmathtruncatemacro{\y}{18*\i}
        \draw[thick] (0,0)-- (\y:.05) ;
    }
    \end{scope}
    \begin{scope}[shift = {(0,0.66)}]
    \foreach \i in {0,...,6}
    {
        \pgfmathtruncatemacro{\y}{18*\i}
        \draw[thick] (0,0)-- (\y:.05) ;
    }
    \end{scope}
    \end{scope}

     \node[label=left:{$\theta$}] at (1.75,0.42) {$\bullet$};
     \draw[thick, blue, fill, fill opacity = 0.2, postaction={draw,decorate, blue, decoration={border, amplitude=0.09cm, angle=270, segment length = .25cm}}] plot [smooth cycle, tension=0.5] coordinates { (0.5, 0.08) (1.8,0.08) (1.8,0.55) };
    \end{scope}
    
    \end{scope}
    \end{tikzpicture}
    \end{center}
    \caption{Counterclockwise from the top left, we depict $L_\theta$, $w_1(L_\theta)$, and $w_2 (L_\theta)$ in $(M_\RR/M)$ with the Cox stop for the Hirzebruch surface of type three $\mathbb{F}_3$ with $\sX_1 = \mathbb{F}_3$ and $\sX_2 = \PP(1,1,3)$. 
    \zcref{lem:nefpulltocox} guarantees that there is a Hamiltonian isotopy from $L_\theta$ to $w_2(L_\theta)$ in the complement of $\stp_{\Cox}$ as is easily seen pictorially.
    There is no such isotopy from $L_\theta$ to $w_1(L_\theta)$.}
    \label{fig:coxbtisotopy}
\end{figure}

\zcref{fig:coxbtisotopy} demonstrates \zcref{lem:nefpulltocox} for the Cox stop corresponding to the Hirzebruch surface of type 3.
\zcref{lem:forwardwrapgeneration} and \zcref{lem:nefpulltocox} together imply that $\cW(T^*(M_\RR/M), \stp_{\Cox})$ is generated by Lagrangians admitting a wrapping to $\stp_{\Cox}$ avoiding $\stp_{\tsX}$ so we also have a functor
\[ \tilde{w} \colon \Tw \cW(T^*(M_\RR/M), \stp_{\Cox}) \to \Tw \cW(T^*(M_\RR/M), \stp_{\tsX})  \]
adjoint to stop removal and as easily seen by construction (or the corresponding diagram for stop removal), the diagram
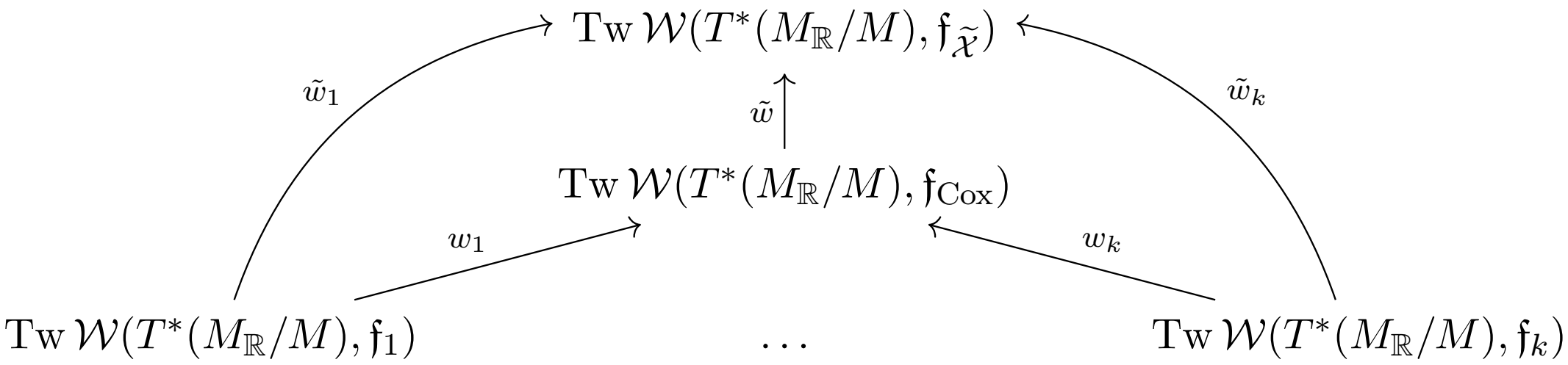
\begin{equation} \label{eq:adjdiagram}
    \begin{tikzcd}
       \, &  \Tw \cW(T^*(M_\RR/M), \stp_{\tsX}) & \, \\
       \, & \Tw \cW(T^*(M_\RR/M), \stp_{\Cox}) \arrow{u}{\tilde{w}} & \,\\
        \Tw \cW(T^*(M_\RR/M), \stp_{1}) \arrow{ur}{w_1} \arrow[bend left]{uur}{\tilde{w}_1} & \hdots & \Tw \cW(T^*(M_\RR/M), \stp_{k}) \arrow[swap]{ul}{w_k} \arrow[bend right,swap]{uul}{\tilde{w}_k}
    \end{tikzcd}
\end{equation}
commutes, which is the last ingredient to give this section's proof of \zcref{thm:main}. 

\begin{thm} \label{thm:s2mainthm}
    There is a quasi-equivalence $\Psi_{\Cox} \colon \Tw \cW(T^*(M_\RR/M), \stp_{\Cox}) \to D^{\dg}_{\Cox}(X)$ taking $L_\theta$ to $\cO_{\Cox}(D_\theta)$ for all $\theta \in M_\RR/M$ and such that
\begin{equation} \label{eq:coxhmsdiag}
    \begin{tikzcd}
        \Tw \cW(T^*(M_\RR/M), \stp_{\tsX}) \arrow{r}{\Psi_{\widetilde{\Sigma},\widetilde{\beta}}} & D^{\dg}(\tsX)  \\ 
        \Tw \cW(T^*(M_\RR/M), \stp_{\Cox}) \arrow{r}{\Psi_{\Cox}} \arrow{u}{\tilde{w}} & D^{\dg}_{\Cox}(X) \arrow[hook]{u}  \\ 
        \Tw \cW(T^*(M_\RR/M), \stp_{i}) \arrow{r}{\Phi_i} \arrow{u}{w_i}& D^{\dg}(\sX_{i}) \arrow{u}{\pi^*_i} 
    \end{tikzcd}
\end{equation}
    commutes up to natural quasi-isomorphism for all $i$. 
\end{thm}
\begin{proof}
    By \zcref{lem:nefpulltocox}, $\tilde{w}(\Tw \cW(T^*(M_\RR/M), \stp_{\Cox}))$ is the full subcategory of $\Tw \cW(T^*(M_\RR/M), \stp_{\tsX})$ generated by the $\tilde{w}_i (\Tw \cW(T^*(M_\RR/M), \stp_{i}))$.
    Moreover, $\Psi_{\widetilde{\Sigma}, \widetilde{\beta}} \circ \tilde{w}_i \simeq \pi_i^* \circ \Phi_i$ by \zcref{lem:stopremovemirror}. 
    Therefore, $\Psi_{\widetilde{\Sigma}, \widetilde{\beta}}$ restricts to $\tilde{w}(\Tw \cW(T^*(M_\RR/M), \stp_{\Cox}))$ to give an equivalence $\Psi_{\Cox}$ with $D^{\dg}_{\Cox}(X)$, which is defined to be the subcategory of $D^{\dg}(\tsX)$ generated by the $\pi_i^*D^{\dg}(\sX_i)$. 
    Defining $\Psi_{\Cox}$ in this manner makes the top square of \eqref{eq:coxhmsdiag} manifestly commute. 
    Commutativity of the bottom square follows by commutativity of the outer square constructed by composing the vertical arrows as in \eqref{eq:adjdiagram}.

    Finally, by \zcref{prop:BTlagrangianisotopy}, \zcref{lem:stopremovemirror}, and \zcref{lem:nefpulltocox}, we have
    \[ \Psi_{\Cox}(L_\theta) = \Psi_{\Cox}(w_i(L_\theta)) = \pi_i^* \Phi_i(L_\theta) = \pi_i^*\cO_{\sX_i}(D_\theta) = \cO_{\Cox}(D_\theta) \]
    where $i$ is such that $-D_\theta$ has image in $\Gamma_i$. 
\end{proof}

Before ending this section with an application, we make a couple of remarks on variations of the construction that we have just carried out.

\begin{rem}
    Let $\sX_1$ and $\sX_2$ be any two smooth semiprojective toric DM stacks whose underlying fans have the same support.
    Further, let $\stp_1$ and $\stp_2$ be their mirror FLTZ skeletons. 
    By choosing a common refinement and using \zcref{lem:forwardwrapgeneration}, we always have fully faithful functors $w_i \colon \cW(T^*(M_\RR/M), \stp_i) \to \cW(T^*(M_\RR/M), \stp_1 \cup \stp_2)$. 
    However, in contrast to \zcref{lem:nefpulltocox}, the images of $w_1$ and $w_2$ need not generate. 
    For example, we can take $\sX_1 = \PP^2$ and $\sX_2 = \PP^2$ with $\Sigma_2 = - \Sigma_1$. 
    Then, $\stp_1 \cup \stp_2$ is the FLTZ skeleton of the blow-up of $\PP^2$ at its three toric fixed points.
    In particular, $K_0(\Tw \cW(T^*(M_\RR/M), \stp_1 \cup \stp_2))$ has rank six, but the map from the rank six module $K_0(\Tw \cW(T^*(M_\RR/M), \stp_1)) \oplus K_0(\Tw \cW(T^*(M_\RR/M), \stp_2))$ has kernel since the mirrors to $\cO_{\sX_i}$ both map to the structure sheaf.
\end{rem}

\begin{rem} \label{rem:micropullback}
    Although we have made the choice to carry out the proof in this section directly in the geometric setting of Fukaya categories, we expect a similar argument to go through using the coherent-constructible correspondence \cite{fang2011categorification,fang2014coherent,kuwagaki2020nonequivariant} and the equivalence of microlocal sheaf categories with wrapped Fukaya categories \cite{ganatra2024microlocal}.
    In fact, at the level of microsheaves, the functoriality in \zcref{lem:stopremovemirror} is already established in \cite[Theorem 3.8]{fang2011categorification} and \cite[Theorem 5.16]{fang2014coherent}. 
    However, one still needs to be careful when passing this functoriality to Fukaya categories as the functor in \cite{kuwagaki2020nonequivariant} that interfaces well with \cite{ganatra2024microlocal} differs from that of \cite{fang2011categorification} by a twist by the canonical.
    In addition, the topological isotopy argument in \zcref{lem:nefpulltocox} does not seem well-suited to microsheaves and would likely need to be replaced using \cite[Proposition 5.5]{favero2025homotopy}, which is much closer to the algebro-geometric argument in \cite{ballard2025king}. 
\end{rem}

Since \zcref{thm:s2mainthm} proves \zcref{thm:main} compatibly with the natural pushforward and pullback functors, it allows us to work with objects of the Cox category directly and geometrically on the mirror.
For example, using \zcref{lem:nefpulltocox}, we already have a geometric proof that $\Theta_{\Cox}$ generates $D_{\Cox}(X)$. 
We also obtain an independent and geometric argument for the main technical lemma from \cite[Lemma 1.6]{ballard2025king} used to prove tilting.

\begin{cor}[$\Theta$-transform lemma] \label{thm:thetatransform}
    For all $j$ and all $\theta \in M_\RR/M$, $(\pi_j)_* \cO_{\Cox}(D_\theta) = \cO_{\sX_j}(D_\theta)$. 
\end{cor}
\begin{proof}
    For all $\theta \in M_\RR/M$, we have $ \Psi_{\Cox} (L_\theta) = \cO_{\Cox}(D_\theta)$ by \zcref{thm:s2mainthm}.
    Taking adjoints to the vertical functors in \eqref{eq:coxhmsdiag}, it is enough to show that for all $j$, the stop removal functor $r_j \colon \cW(T^*(M_\RR/M), \stp_{\Cox}) \to \cW(T^*(M_\RR/M), \stp_j)$ satisfies $\Phi_{j}(r_j(L_\theta)) = \cO_{\sX_j}(D_\theta)$.
    However, this follows immediately from \zcref{prop:BTlagrangianisotopy} since $r_j(L_\theta) = L_\theta$ by definition. 
\end{proof}

\section{Direct computation stopped at the Cox skeleton} \label{sec:compute}

Our third proof of \zcref{thm:main} will, in some sense, rely on the fewest previous results, particularly for Fukaya categories.
We will use an explicit description of the endomorphism algebra of the tilting object for $D_{\Cox}$ and match that with a direct computation of the endomorphism algebra of the Bondal-Thomsen Lagrangians in $\cW(T^*(M_\RR/M), \stp_{\Cox})$. 

First, let us recall the description of the endomorphism algebra $A_\Theta$ of the direct sum of the Bondal-Thomsen line bundles $\cO_{\Cox}(D_\theta)$ in $D_{\Cox}$.\footnote{Note that this notation agrees with our earlier use of $A_\Theta$ in \eqref{eq:atheta}.}
Namely, \cite[Corollaries 4.26 and 4.28]{ballard2025king} show that
\[ \hom_{D_{\Cox}}( \cO_{\Cox}(D_{\theta_1}), \cO_{\Cox}(D_{\theta_2} )) = \Bbbk \langle P_{\thetal_1} \cap (\thetal_{2} + M) \rangle \]
where $P_{\thetal}$ is defined in \eqref{eq:pthetadef} and the multiplication
\[ \Bbbk \langle P_{\thetal_2} \cap (\thetal_3 + M) \rangle \otimes \Bbbk \langle P_{\thetal_1} \cap (\thetal_2 + M) \rangle \to  \Bbbk \langle P_{\thetal_1} \cap (\thetal_3 + M) \rangle \]
is given by $ (\thetal_3 + k) \otimes (\thetal_2 + m) \mapsto \thetal_3 + (k + m)$. 
It is tempting to use this combinatorial description directly for the wrapped Fukaya category as a positive cofinal wrapping of $L_\theta$ lifts to Lagrangians in $T^*M_\RR$ whose images in $M_\RR$ converge to $P_{\thetal}$. 
However, as the $P_{\thetal}$ are not full-dimensional and the wrapped Lagrangians do not admit simple descriptions as inward or outward conormals, we take a different approach and wrap negatively.

We start with another combinatorial model for the endomorphism algebra of the Bondal-Thomsen tilting object. 
Recall from \eqref{eq:qthetadef}, that associated to each $\thetal \in M_\RR$ we have another polytope
 \[ Q_{\thetal} = \{ k \in M_\RR \st \langle k, u_\rho \rangle \geq \lceil \langle \thetal, u_\rho \rangle \rceil - 1 \text{ for all } \rho \in \Sigma(1) \}, \]
 which is full-dimensional as $\thetal$ lies in the interior of $Q_{\thetal}$, and $Q_{\thetal}$ depends only on the image $\theta \in M_\RR/M$ of $\thetal$ up to translation by $M$. 
 See \zcref{fig:qolytopeexamples}.
 We define an algebra $B_\Theta$ as the direct sum of all $\Bbbk \langle (\thetal_1 + M) \cap Q_{\thetal_2}^\circ \rangle$ for $\thetal_1, \thetal_2$ ranging over distinct elements of $\Theta_{\Cox}$ and multiplication given by $(\thetal_2 + k) \otimes (\thetal_1 + m) \mapsto \thetal_1 + k + m$.

 \begin{figure}
    \begin{center}
    \begin{tikzpicture}[decoration=border]
    \begin{scope}[scale=3]

    \draw [thick, postaction={draw,decorate, black, decoration={border, amplitude=0.09cm, angle=90, segment length = .25cm}}]
         (0,1) -- (0,0) -- (1,0);
    \draw [thick, postaction={draw,decorate, black, decoration={border, amplitude=0.09cm, angle=90, segment length = .25cm}}]
         (0,1) -- (1,1) -- (1,0);
    \draw [thick, postaction={draw,decorate, black, decoration={border, amplitude=0.09cm, angle=270, segment length = .25cm}}]
        (0,1) -- (1,1);
    \draw [thick, postaction={draw,decorate, black, decoration={border, amplitude=0.09cm, angle=270, segment length = .25cm}}]
        (0,0) -- (1,0);
    \draw [thick, postaction={draw,decorate, black, decoration={border, amplitude=0.09cm, angle=90, segment length = .25cm}}]
        (1,1) -- (1,0);
    \draw [thick, postaction={draw,decorate, black, decoration={border, amplitude=0.09cm, angle=90, segment length = .25cm}}]
        (0,0) -- (1,0.33);
    \draw [thick, postaction={draw,decorate, black, decoration={border, amplitude=0.09cm, angle=90, segment length = .25cm}}]
        (0,0.33) -- (1,0.66);
    \draw [thick, postaction={draw,decorate, black, decoration={border, amplitude=0.09cm, angle=90, segment length = .25cm}}]
        (0,0.66) -- (1,1);

    \node[label=left:{$\thetal_1$}] at (0.4,0.9) {$\bullet$};
    \draw[ultra thick, blue, fill, fill opacity= 0.2] 
        (1,1) -- (0,1) -- (0,0.66) -- (1,1);
    \node[label=above:{\color{blue} $Q_{\thetal_1}$}] at (0.6, 1) { };

    \begin{scope}[shift = {(1.5,0)}]
        \draw [thick, postaction={draw,decorate, black, decoration={border, amplitude=0.09cm, angle=90, segment length = .25cm}}]
         (0,1) -- (0,0) -- (3,0);
    \draw [thick, postaction={draw,decorate, black, decoration={border, amplitude=0.09cm, angle=90, segment length = .25cm}}]
         (0,1) -- (3,1) -- (3,0);
    \draw [thick, postaction={draw,decorate, black, decoration={border, amplitude=0.09cm, angle=270, segment length = .25cm}}]
        (0,1) -- (3,1);
    \draw [thick, postaction={draw,decorate, black, decoration={border, amplitude=0.09cm, angle=270, segment length = .25cm}}]
        (0,0) -- (3,0);
    \draw [thick, postaction={draw,decorate, black, decoration={border, amplitude=0.09cm, angle=90, segment length = .25cm}}]
        (1,1) -- (1,0);
    \draw [thick, postaction={draw,decorate, black, decoration={border, amplitude=0.09cm, angle=90, segment length = .25cm}}]
        (2,1) -- (2,0);
    \draw [thick, postaction={draw,decorate, black, decoration={border, amplitude=0.09cm, angle=90, segment length = .25cm}}]
        (2,0) -- (3,0.33);
    \draw [thick, postaction={draw,decorate, black, decoration={border, amplitude=0.09cm, angle=90, segment length = .25cm}}]
        (1,0) -- (3,0.66);
    \draw [thick, postaction={draw,decorate, black, decoration={border, amplitude=0.09cm, angle=90, segment length = .25cm}}]
        (0,0) -- (3,1);
    \draw [thick, postaction={draw,decorate, black, decoration={border, amplitude=0.09cm, angle=90, segment length = .25cm}}]
        (0,0.33) -- (2,1);
    \draw [thick, postaction={draw,decorate, black, decoration={border, amplitude=0.09cm, angle=90, segment length = .25cm}}]
        (0,0.66) -- (1,1);

    \node[label=right:{$\thetal_2$}] at (0.5,0.38) {$\bullet$};
    \draw[ultra thick, blue, fill, fill opacity= 0.2] 
         (0,1) -- (3,1) -- (0,0) -- (0,1);
    \node[label=above:{\color{blue} $Q_{\thetal_2}$}] at (1.5, 1) { };
    \end{scope}
    
    \end{scope}
    \end{tikzpicture}
    \end{center}
    \caption{Examples of $Q_{\thetal}$ drawn on the periodic hyperplane arrangement on $M_\RR$ that lifts the Bondal stratification for the Hirzebruch surface of type three $\mathbb{F}_3$ for the same $\thetal_1, \thetal_2$ as in \zcref{fig:polytopeexamples}.}
    \label{fig:qolytopeexamples}
\end{figure}

\begin{lemma}
    There is an isomorphism of algebras $A_\Theta \simeq B_\Theta$.
\end{lemma}
\begin{proof}
    Let $\thetal_1, \thetal_2 \in M_\RR$.
    We will identify $P_{\thetal_1} \cap (\thetal_2 + M)$ with $(\thetal_1 + M) \cap Q^\circ_{\thetal_2}$. 
    Indeed, if $m \in M$, we have
    \begin{align*}
        \thetal_2 + m \in P_{\thetal_1} &\iff \langle \thetal_2 + m, u_\rho \rangle \leq \lceil \langle \thetal_1, u_\rho \rangle \rceil \text{ for all } \rho \in \Sigma(1) \\
        &\iff \lceil \langle \thetal_2, u_\rho \rangle \rceil \leq \lceil \langle \thetal_1 - m, u_\rho \rangle \rceil \text{ for all } \rho \in \Sigma(1) \\
        &\iff \lceil \langle \thetal_2, u_\rho \rangle \rceil <  \langle \thetal_1 - m, u_\rho \rangle + 1 \text{ for all } \rho \in \Sigma(1) \\
        &\iff  \langle \thetal_1 - m \rangle > \lceil \langle \thetal_2, u_\rho \rangle \rceil - 1 \text{ for all } \rho \in \Sigma(1) \\
        &\iff \thetal_1 - m \in Q_{\thetal_2}^\circ
    \end{align*}
    using that $\langle m, u_\rho \rangle \in \ZZ$ for all $\rho \in \Sigma(1)$. 
    Since this identification simply takes $\thetal_2 + m$ to $\thetal_1 - m$, it respects the algebra structure. 
\end{proof}

It remains to show that $B_\Theta$ is also the endomorphism algebra of the Bondal-Thomsen Lagrangians in $\cW(T^*(M_\RR/M), \stp_{\Cox})$. 
First, if $X$ is not projective, we choose $\widehat{\Sigma}(1) \supset \Sigma(1)$ so that $0$ is in the interior of the convex hull of the rays in $\widehat{\Sigma}(1)$ and all rays in $\widehat{\Sigma}(1) \setminus \Sigma(1)$ lie outside $|\Sigma|$. 
Then, we let $\tilde{L}_{Q_{\thetal}^\eps}^-$ in $T^*M_\RR$ be a smoothing of the inward conormal of a convex smoothing of
\begin{equation} \label{eq:qeps}
 	Q_{\thetal}^{\eps} = \left\{ k \in M_\RR \st \begin{array}{c} \langle k, u_\rho \rangle \geq \lceil \langle \thetal, u_\rho \rangle \rceil - 1 + \eps_\rho \text{ for all } \rho \in \Sigma(1) \text{ and } \\ \langle k, u_\rho \rangle \geq \langle \thetal, u_\rho \rangle + 1 - 1/\eps_\rho \text{ for all } \rho \in \widehat{\Sigma}(1) \setminus \Sigma(1) \end{array} \right\} 
 \end{equation}
for $\eps = (\eps_\rho)_{\rho \in \widehat{\Sigma}(1)}$ with all $\eps_\rho$ small and positive, which implies that $Q^\eps_\theta$ is full-dimensional.
Note that our particular choice for the right-hand side of the inequality in \eqref{eq:qeps} involving $\rho \in \widehat{\Sigma}(1)\setminus \Sigma(1)$ is made for ease of notation in the proof of \zcref{lem:lqisltheta}, and the only important feature is that it goes to $-\infty$ as $\eps_\rho \to 0$.
After perturbing by a strictly concave function on $Q_{\thetal}$, we can ensure that $\tilde{L}_{Q_{\thetal}^\eps}^-$ is a section of $T^*M_\RR \to N_\RR$ and thus has a well-defined Lagrangian image $L_{Q_{\thetal}^\eps}^-$ in $T^*(M_\RR/M)$. 
We will assume that the smoothing parameters depend on $\eps$ and go to zero as $\eps$ goes to zero. 
We will need two properties of these Lagrangians that we now prove.

\begin{lemma} \label{lem:cofinalqwrapping}
    For all $\thetal \in M_\RR$, taking each $\eps_\rho$ to zero monotonically exhibits a negative cofinal wrapping of $\tilde{L}_{Q_{\thetal}^\eps}^-$ in $(T^*M_\RR, \tilde{\stp}_{\Cox})$. 
\end{lemma}
\begin{proof}
    As we are taking (smoothings of) inward conormals and $Q_{\thetal}^{\eps} \subset Q_{\thetal}^{\eps'}$ if $\eps_\rho > \eps'_\rho$ for all $\rho \in \widehat{\Sigma}(1)$, this is a negative isotopy.
    To show that it is disjoint from $\tilde{\stp}_{\Cox}$, we first examine the faces of $Q_{\thetal}^{\eps}$ that contain some $\rho \in \Sigma(1)$ in their conormal.
    Recall that $\tilde{\stp}_{\Cox}$ is a union of sets indexed by $j$ and $\sigma \in \Sigma_j$ of the form
   \begin{equation} \label{eq:sigmastop}
    	 \tilde{\stp}_{\sigma} = \partial_\infty \{ (m,u) \st u \in \sigma \text{ and } \langle m, u_\rho \rangle \in \ZZ \text{ for all } \rho \in \sigma(1) \}. 
    \end{equation}
    In particular, if $\rho \in \sigma$, then there is a $c_\rho \in \mathbb{Q}$ such that $\langle m , u_\rho \rangle = c_\rho$ for all  $(m, u) \in \tilde{\stp}_{\sigma}$.
    For $\rho \in \Sigma(1)$ and small $\eps_\rho$, the facet of $Q^\eps_{\thetal}$ with conormal $\rho$ is contained in the open strip 
    \begin{equation} \label{eq:proofstrip}
    	 \left\{ k \in M_\RR \st \lceil \langle \thetal, u_\rho \rangle \rceil - 1 < \langle k , u_\rho \rangle < \lceil \langle \thetal, u_\rho \rangle \rceil - 1 + \frac{1}{m_\rho} \right\} 
    \end{equation}
    where $m_\rho$ is the largest denominator of any of the $c_\rho$. 
    Thus, the conormal of $Q^\eps_{\thetal}$ cannot intersect $\tilde{\stp}_{\Cox}$ at any face containing a $\rho \in \Sigma(1)$.
    The remaining faces of $Q^\eps_{\thetal}$ have conormals disjoint from $|\Sigma|$ at infinity.
    Therefore, we deduce that the conormal to $Q^\eps_{\thetal}$ does not intersect $\tilde{\stp}_{\Cox}$ for small positive $\eps_\rho$, and, hence the same is true for $\tilde{L}_{Q_{\thetal}^\eps}^-$.

    Moreover, we have that, over $|\Sigma|$, $\tilde{L}_{Q_{\thetal}^\eps}^-$ limits to $-\tilde{\LL}(Q_{\thetal})$ where $\tilde{\LL}(Q_{\thetal})$ is the preimage in $T^*M_\RR$ of $\LL(Q_\theta)$ as defined in \eqref{eq:llp}, and $-\partial_\infty \tilde{\LL}(Q_{\thetal}) \subset \tilde{\stp}_{\Cox}$ by \eqref{eq:exitaspolytope} and \zcref{prop:equalityofskeleta}. 
    Away from $|\Sigma|$, $\partial_\infty \tilde{L}_{Q_{\thetal}^\eps}^-$ is eventually disjoint from any compact subset of $\partial_\infty T^*(M_\RR)$.
    It then follows from \cite[Lemma 2.2]{ganatra2024sectorial} that the wrapping is cofinal.
\end{proof}

\begin{lemma} \label{lem:lqisltheta}
    For all $\thetal \in M_\RR$, there is an isotopy of exact cylindrical at infinity Lagrangians avoiding $\tilde{\stp}_{\Cox}$ from $L_{\thetal} = \tilde{L}_\theta$ to $\tilde{L}_{Q_{\thetal}^\eps}^-$ 
\end{lemma}
\begin{proof} For $\rho \in \Sigma(1)$, let $\delta_\rho$ be such that $\lceil \langle \thetal, u_\rho \rangle \rceil - 1 + \delta_\rho = \langle \thetal, u_\rho \rangle$, and for $\rho \in \widehat{\Sigma}(1) \setminus \Sigma(1)$, let $\delta_\rho = 1$. 
Then, $Q_{\thetal}^\delta = \{ \thetal \}$. 
Further, if $\eps_\rho$ is slightly less than $\delta_\rho$ for all $\rho$, $Q^\eps_{\thetal}$ is a full-dimensional polytope with $\thetal$ in its interior and contained in a small ball around $\thetal$, and thus there is a Hamiltonian isotopy between $\tilde{L}_{Q_{\thetal}^\eps}^-$ and $\tilde{L}_\theta$ avoiding $\tilde{\stp}_{\Cox}$. 
Thus, it is enough to show that the inward conormal of $Q^{\eps}_{\thetal}$ avoids $\tilde{\stp}_{\Cox}$ for $\eps_\rho \in (0, \delta_\rho)$ as we then obtain the desired isotopy by smoothing.

This will follow from a similar, but more careful, argument to the proof of \zcref{lem:cofinalqwrapping} which replaces \eqref{eq:proofstrip} with 
\begin{equation} \label{eq:proofstrip2}
    	 \left\{ k \in M_\RR \st \lceil \langle \thetal, u_\rho \rangle \rceil - 1 < \langle k , u_\rho \rangle <  \langle \thetal, u_\rho \rangle \right\} 
  \end{equation}
 for each $\rho \in \Sigma(1)$. 
 For all $\rho \in \Sigma(1)$, the facet of $Q^\eps_{\thetal}$ with conormal $\rho$ lies in \eqref{eq:proofstrip2} for $\eps_\rho \in (0, \delta_\rho)$ by definition. 
By the same argument as in the proof of \zcref{lem:cofinalqwrapping}, $Q^{\eps}_{\thetal}$ cannot intersect $\tilde{\stp}_{\Cox}$ on any facet with conormal in $\widehat{\Sigma}(1)\setminus \Sigma(1)$. 
Suppose that $Q^\eps_{\thetal}$ intersects some $\tilde{\stp}_\sigma$, as defined in \eqref{eq:sigmastop}, over a facet with conormal $\rho \in \Sigma(1)$. 
Then, there is a $j$ with $\sigma \in \Sigma_j$ and $\rho \in \sigma$. 
Moreover, at the intersection point $(m, u)$, we have $\langle m, u_\alpha \rangle \in \ZZ$ and $\langle m, u_\alpha \rangle \geq \lceil \langle \thetal, u_\alpha \rangle \rceil -1 + \eps_\rho > \lceil \langle \thetal, u_\alpha \rangle \rceil -1$ for all $\alpha \in \sigma(1)$. 
It follows that $\langle m, u_\alpha \rangle \geq \langle \thetal, u_\alpha \rangle$ for all $\alpha \in \sigma(1)$ from which we further deduce that $\langle m, u_\rho \rangle \geq \langle \thetal, u_\rho \rangle$, which contradicts that $m$ is in the set defined in \eqref{eq:proofstrip2}. 
Therefore, we conclude that there is no intersection.
\end{proof}

With that setup in hand, this section's proof of \zcref{thm:main} is reduced to a direct calculation in Floer theory.
In fact, it is essentially the basic calculation of the endomorphism algebra of a cotangent fiber in $T^*(M_\RR/M)$ underlying homological mirror symmetry for the algebraic torus as exposited, for example, in \cite[Section 4]{auroux2014beginners}.
A similar calculation of the homogeneous coordinate ring of a projective toric variety via a perturbation of a cotangent fiber appears in \cite[Sections 3.4 and 3.5]{abouzaid2006homogeneous} (see also \cite[Section 3.4]{hanlon2019monodromy}).
However, given our setup, it will be most convenient to directly use the version of this calculation from \cite[Section 5]{ganatra2024microlocal}. 

\begin{thm} \label{thm:s3mainthm}
    The object $\bigoplus L_\theta$ is tilting in $\cW(T^*(M_\RR, M), \stp_{\Cox})$ and its endomorphism algebra is isomorphic to $B_\Theta$.
    As a consequence, there is an equivalence $\Tw \cW(T^*(M_\RR, M), \stp_{\Cox}) \simeq D^{\dg}_{\Cox}$.
\end{thm}
\begin{proof} The $L_\theta$ generate $\cW(T^*(M_\RR, M), \stp_{\Cox})$ by \cite[Proposition 5.22 and Remark 5.23]{ganatra2024microlocal}.
Thus, we are left to examine their endomorphism algebra.
From our chosen lifts $\tilde{L}_{\theta_1}$ and $\tilde{L}^{-}_{Q_{\thetal_2}^\eps}$ to the universal cover $T^*M_\RR$, we obtain a splitting
\[ \hom_{\cW(T^*(M_\RR/M), \stp_{\Cox})} (L_{\theta_1}, L_{\theta_2}) = \bigoplus_{m \in M} \hom_{\cW(T^*M_\RR, \tilde{\stp}_{\Cox})} \left(\tilde{L}_{\theta_1} +m, \tilde{L}^{-}_{Q_{\thetal_2}^\eps} \right) \]
respecting the $A_\infty$ structure.
Moreover, by \zcref{lem:cofinalqwrapping} and \zcref{lem:lqisltheta}, we have
\[ \hom_{\cW(T^*M_\RR, \tilde{\stp}_{\Cox})} \left(\tilde{L}_{\theta_1} +m, \tilde{L}^{-}_{Q_{\thetal_2}^\eps} \right) = \varinjlim CF\left(\tilde{L}_{\theta_1} +m, \tilde{L}^{-}_{Q_{\thetal_2}^\eps} \right)  \]
for all $m \in M$ where the direct limit is taken over any sequence of $\eps$ with all $\eps_\rho$ tending monotonically to zero. 
After applying the anti-symplectic involution given by fiberwise negation on $T^*M_\RR$, \cite[Lemmas 5.8 and 5.11]{ganatra2024microlocal} compute that
\[ HF\left(\tilde{L}_{\theta_1} +m, \tilde{L}^{-}_{Q_{\thetal_2}^\eps} \right) = \begin{cases} \Bbbk & \thetal_1 + m \in (Q_{\thetal_2}^\eps)^\circ \\ 0 & \text{otherwise} \end{cases} \]
where $\Bbbk$ is in degree zero and generated by the continuation element.\footnote{In fact, by choosing the convex perturbation of $\tilde{L}_{\theta_1} +m = \tilde{L}_{\theta_1 + m}$ to be larger than the restriction of that of $\tilde{L}^{-}_{Q_{\thetal}^\eps}$ to a small ball around $\theta_1 + m$ and assuming $\eps$ is small enough so that $\thetal_1 + m \in (Q_{\thetal_2}^\eps)^\circ$, we can guarantee that the Floer complex itself has a single generator in degree zero.}
We note that $\thetal_1 + m \in (Q_{\thetal_2}^\eps)^\circ$ for sufficiently small $\eps$ if and only $\thetal_1 + m \in Q_{\thetal_2}^\circ$. 
Now, we observe that $\thetal_1 + m \in Q_{\thetal_2}^\circ$ implies that $Q_{\thetal_1}^\circ + m\subset Q_{\thetal_2}^\circ$.
Then, \cite[Lemma 5.10]{ganatra2024microlocal} implies that the map
\[  HF\left(\tilde{L}_{\theta_1} +m, \tilde{L}^{-}_{Q_{\thetal_2}^\eps} \right) \to  HF\left(\tilde{L}_{\theta_2} +k + m, \tilde{L}^{-}_{Q_{\thetal_3}^\eps} \right) \]
given by multiplication by the continuation element in $HF\left(\tilde{L}_{\theta_2} +k, \tilde{L}^{-}_{Q_{\thetal_3}^\eps} \right)  = HF\left(\tilde{L}^{-}_{Q_{\thetal_2}^\eps} + k, \tilde{L}^{-}_{Q_{\thetal_3}^\eps} \right)$
is the identity for small $\eps$ when $\theta_1 + m \in Q_{\theta_2}^\circ$ and $\theta_2 + k \in Q_{\theta_3}^\circ$.
These are the only nonzero multiplications as no other multiplications respect the $M$ grading.

That is, we have shown that the homology endomorphism algebra of $\bigoplus L_\theta$ is isomorphic to $B_\Theta$. 
Since any $A_\infty$ algebra over $\Bbbk$ is quasi-isomorphic to a minimal $A_\infty$ algebra and $B_\theta$ is concentrated in degree $0$, the equivalence $\Tw \cW(T^*(M_\RR, M), \stp_{\Cox}) \simeq D^{\dg}_{\Cox}$ follows (see also the discussion below \zcref{def:coxcategory}).
\end{proof}

\begin{remark}
    In the proof of \zcref{thm:s3mainthm}, we have in fact computed the $M$-graded endomorphism algebra, which in $D_{\Cox}$ comes from the torus-equivariant structure on the $\cO_{\Cox}(D_\theta)$ induced by a choice of $\thetal$.
    In fact, the argument in \zcref{sec:pullback} also gives an $M$-graded equivalence. 
    The fact that there is an $M$-graded equivalence in toric homological mirror symmetry appears already in \cite{abouzaid2009morse}, and the more general case of an extra grading on Floer coming from the universal cover goes back at least to \cite{fukaya2010anchored}.
\end{remark}

\begin{remark} \label{rem:microlocalcompute}
    A careful reader will note that much of the setup in this section is close to \zcref{sec:skeleta}, and this is no accident.
    Indeed, the Fukaya-categorical calculation performed here reflects and uses similar ideas to the sheaf-theoretic calculation from \cite{favero2025homotopy} where the exit sheaves play the role of the $L_{Q_\theta^\eps}^-$.
    Further, we expect that the equivalence $\Tw \cW(T^*(M_\RR/M), \stp_{\Cox}) \simeq D_{\Cox}^{\dg}$ given in this section agrees with that of \zcref{sec:skeleta}, which is given by composing the equivalences of \cite{favero2025homotopy} and \cite{ganatra2024microlocal}.
    We also expect this to agree with the equivalence from \zcref{sec:pullback}, and its microlocal analogue suggested in \zcref{rem:micropullback}. 
    Nonetheless, we find the proof in this section appealing as it both reduces the equivalence to a simple Floer-theoretic calculation and proceeds via first principles.
\end{remark}

\begin{appendix}
    \section{Partial adjoint to stop removal} \label{app:adjoint}

In this short appendix, we construct a partial adjoint functor to the stop removal functor of \cite{ganatra2024sectorial} that is used in \zcref{sec:pullback}. 
This is relatively straightforward once we settle on the appropriate subcategory on which the adjoint is defined, but we set the result apart in an appendix for clarity of exposition and for the opportunity to reset notation from the rest of the paper.

Let $X$ be a Liouville sector\footnote{Note that, in the body of this paper, we are only ever concerned with the Liouville manifold $T^*(M_\RR/M)$.} with closed subsets $\stp \subset \mathfrak g \subset \partial_\infty X$. 

\begin{definition} \label{def:wrapawayg}
    We say that an exact cylindrical Lagrangian $L$ in $X$ with $\partial_\infty L \cap \mathfrak{g} = \emptyset$ can be wrapped to $\stp$ avoiding $\mathfrak{g}$ if there is a positive isotopy $L_t$ of exact cylindrical Lagrangians with $t \in [0, \infty)$ such that $L_0 = L$, $\partial_\infty L_t \cap \mathfrak{g} = \emptyset$ for all $t$, and the isotopy is cofinal in the wrapping category of $L$ in $(X, \stp)$. 
    Further, we call such an isotopy a wrapping of $L$ to $\stp$ avoiding $\mathfrak{g}$.
    
    We define $\cW(X, \mathfrak{g})_{\rightsquigarrow \stp}$ to be the full subcategory of $\cW(X, \stp)$ whose objects are supported on exact cylindrical Lagrangians that do not intersect $\mathfrak{g}$ at infinity and that can be wrapped to $\stp$ avoiding $\mathfrak{g}$. 
\end{definition}

\begin{figure}
\begin{center}
\begin{tikzpicture}
\begin{scope}[scale = 2]
    \draw[thick] (0,0) circle (1);

    \draw[ultra thick, blue] (-0.98, 0.199) to[out=0, in=180] (0.917, 0.4);
    \node at (0, 0.43) {{\color{blue} \large $L$}};
    \draw[ultra thick, red] (-0.995, 0.0999) to[out=0, in=180] (0.8, -0.6);
    \node at (0, -0.1) {{\color{red} \large $L'$}};

    \node at (-1,0) {\LARGE$\bullet$};
    \node at (0.866,0.5) {\LARGE$\bullet$};
    \node at (0.866,-0.5) {$\blacksquare$};
    
\end{scope}
\end{tikzpicture}
\end{center}
\caption{A Liouville disk where the positive isotopy direction is counterclockwise. If $\stp$ consists of only the two points labeled by dots on the boundary and $\mathfrak{g}$ is all three labeled points (the dots and the square), then the blue Lagrangian $L$ can be wrapped to $\stp$ avoiding $\mathfrak{g}$ while the red Lagrangian $L'$ cannot.} \label{fig:wrapawayg}
\end{figure}
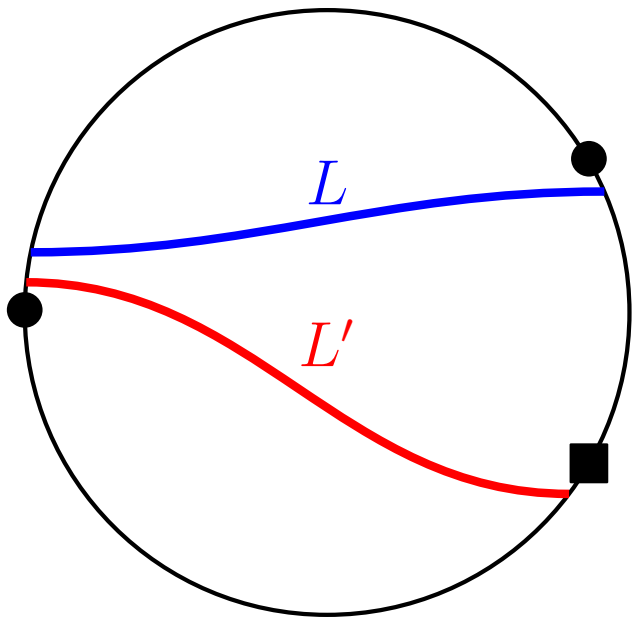

See \zcref{fig:wrapawayg} for an example and non-example of a Lagrangian that can be wrapped to $\stp$ avoiding $\mathfrak{g}$. 

\begin{rem}
    \zcref{def:wrapawayg} is similar to, but distinct from, several concepts defined in \cite{ganatra2024sectorial,ganatra2024microlocal}. 
    First, the underlying mechanism for full faithfulness that we will soon employ is analogous to that underlying \cite[Corollary 10.13]{ganatra2024sectorial} where full faithfulness of a forward stopped inclusion of sectors is proved.
    However, the concept of a forward stopped inclusion does not quite fit our needs as we allow for a meaningful change to the stop rather than a change to the ambient $X$. 

    In addition, forward stopped Lagrangians in $(X, \stp)$ in the sense of \cite[Definition 6.4]{ganatra2024microlocal} often can be wrapped to $\stp$ avoiding $\mathfrak{g}$. 
    Indeed, if $\mathfrak{g}$ is mostly Legendrian, then a general position argument \cite[Lemma 2.4]{ganatra2024sectorial} implies that forward stopped Lagrangians in $(X, \stp)$ can be wrapped to $\stp$ avoiding $\mathfrak{g}$. 
    For a projective toric variety, all tropical Lagrangian sections in the mirror are forward stopped, which would allow for some shortcuts in that setting as there is a formal adjoint on proper modules.
    However, the semiprojective case still requires a more flexible definition, and the approach taken here is more direct.
\end{rem}

With \zcref{def:wrapawayg} in hand, the partial adjoint functor to stop removal can be colloquially described as simply regarding an object of $\cW(X, \mathfrak{g})_{\rightsquigarrow \stp}$ as an object of $\cW(X, \mathfrak{g})$.
We now make this precise. 
Let $\mathcal{A}$ and $\mathcal{B}$ be $A_\infty$-categories. 
Following \cite[Appendix A]{ganatra2024homological}, given a subcategory $i \colon \mathcal{C} \to \mathcal{B}$ and a functor $f \colon \mathcal{A} \to \mathcal{B}$, we call $g \colon \mathcal{C} \to \mathcal{A}$ a partial left adjoint to $f$ defined on $\mathcal{C}$ if the right graph bimodule of $f$ restricted to $\mathcal{C}$, $\hom_{\mathcal{B}}(i(-), f(-))$, is quasi-isomorphic to the left graph bimodule of $g$, $\hom_{\mathcal{A}}(g(-), -)$.\footnote{However, our convention for homotopy categories of $A_\infty$ categories is that $\hom_{\mathrm{Ho}(\mathcal A)} (A , B) = H^\bullet( \hom_{\mathcal{A}} (A,B))$ unlike the convention of \cite{ganatra2024homological}, and we have adjusted the definition accordingly.} 

\begin{prop} \label{prop:adjexists}
    For any Liouville sector and closed subsets $\stp \subset \mathfrak{g} \subset \partial_\infty X$, the stop removal functor $r \colon \cW(X, \mathfrak{g}) \to \cW(X, \stp)$ has a fully faithful partial adjoint
    \[ w \colon \cW(X, \mathfrak{g})_{\rightsquigarrow \stp} \to \cW(X,\mathfrak{g}) \]
   that is the identity on objects.
\end{prop}
\begin{proof}
    The key to the argument is the observation that a wrapping of $L$ to $\stp$ avoiding $\mathfrak{g}$ is also cofinal in the wrapping category of $L$ in $(X, \mathfrak{g})$ since it avoids $\mathfrak{g}$ and is cofinal in $(X, \mathfrak{f})$. 

    To implement this, we first note that by \cite[Corollary A.6]{ganatra2024homological}, it is enough for the existence of the partial adjoint to show that for any $L \in \cW(X, \mathfrak{g})_{\rightsquigarrow \stp}$ the Yoneda module $\hom_{\cW(X, \stp)}(L, r(-))$ is representable as a $\cW(X, \mathfrak{g})$-module by $L$, which can be regarded as an object of $\cW(X, \mathfrak{g})$ since it is supported on a cylindrical Lagrangian that avoids $\mathfrak{g}$ at infinity.
    To see this, let $L_t$ be a wrapping of $L$ to $\stp$ avoiding $\mathfrak{g}$ and let $L^{(j)} = L_j$ for $j \in \NN$.
    By cofinality of the sequence $L^{(j)}$, we obtain natural quasi-isomorphisms 
    \begin{equation} \label{eq:cofinality}
    \hom_{\cW(X,\stp)}(L, L' = r(L') ) \cong \varinjlim_{j} CF(L^{(j)}, L') \cong \hom_{\cW(X, \mathfrak{g})} (L, L') 
    \end{equation} 
    for any $L' \in \cW(X,\mathfrak{g})$.\footnote{We note that this is essentially the same argument as in \cite[Lemma 3.12]{ganatra2024sectorial} where we reach a stronger conclusion since we assume a cofinal wrapping that never crosses $\mathfrak{g}$.}
    Thus, we conclude that the partial adjoint exists and is the identity on objects. 

    Supposing that $L'$ also can be wrapped to $\stp$ avoiding $\mathfrak{g}$ in \eqref{eq:cofinality}, we see immediately that the partial adjoint is fully faithful.
\end{proof}

Note that, although full faithfulness of $w$ is essentially immediate in the direct argument above, it can also be deduced more abstractly from the fact that the stop removal $r \colon \cW(X, \mathfrak{g}) \to \cW(X, \stp)$ is a localization.

\begin{remark}
    We note that it is equally possible to define a right partial adjoint to stop removal on the subcategory of Lagrangians that admit a \emph{negative} wrapping to $\stp$ avoiding $\mathfrak{g}$ by making the appropriate transpositions. 
\end{remark}

Our notation $w$ for the partial adjoint stands for `wrapping' even though the functor is the identity on objects of $\cW(X, \mathfrak{g})_{\rightsquigarrow \stp}$. 
Often, there are objects of $\cW(X, \stp)$ that cannot be wrapped to $\stp$ avoiding $\mathfrak{g}$ (for instance, the Lagrangian itself might intersect $\mathfrak{g}$ at infinity), but are quasi-isomorphic to or generated by objects in $\cW(X, \mathfrak{g})_{\rightsquigarrow \stp}$.
In that case, the functor $w$ can often be described object-wise by isotoping the Lagrangian to one in $\cW(X, \mathfrak{g})_{\rightsquigarrow\stp}$ or any further wrapping thereof to $\mathfrak{f}$ avoiding $\mathfrak{g}$. 
For an example, see \zcref{fig:coxbtisotopy}.
In fact, in the body of the paper, we are concerned with the case where all of $\cW(X,\stp)$ is generated by $\cW(X, \mathfrak{g})_{\rightsquigarrow \stp}$, and thus we get an adjoint on the whole category of twisted complexes.

\end{appendix}

\printbibliography

\Addresses

\end{document}